\documentclass[11pt,a4paper]{amsart}
\usepackage[T1]{fontenc}
\usepackage{lmodern,amsmath,amssymb,mathtools,microtype}
\usepackage[a4paper,textwidth=148mm,textheight=225mm,centering,headheight=14pt]{geometry}
\usepackage[hidelinks]{hyperref}
\hypersetup{pdftitle={A proof of the Korchm\'aros--Torres conjecture on the genus of maximal curves},pdfauthor={Saeed Tafazolian}}
\numberwithin{equation}{section}
\allowdisplaybreaks[2]

\newtheorem{theorem}{Theorem}[section]
\newtheorem{lemma}[theorem]{Lemma}
\newtheorem{proposition}[theorem]{Proposition}
\newtheorem{corollary}[theorem]{Corollary}
\theoremstyle{remark}
\newtheorem{remark}[theorem]{Remark}
\newtheorem*{remark*}{Remark}
\newtheorem{example}[theorem]{Example}
\newcommand{\F}{\mathbb F}
\newcommand{\PP}{\mathbb P}
\newcommand{\D}{\mathcal D}
\newcommand{\M}{\mathcal M}

\newcommand{\Diff}{\operatorname{Diff}}

\title[The Korchm\'aros--Torres genus conjecture]{A proof of the Korchm\'aros--Torres conjecture on the genus of maximal curves}
\author{Saeed Tafazolian}
\address{Departamento de Matem\'atica, IMECC, Universidade Estadual de Campinas, Campinas, SP, Brazil}
\email[Corresponding author]{tafazolian@ime.unicamp.br}
\begin{document}
\begin{abstract}
We prove the Korchm\'aros--Torres conjecture on the genus of maximal curves over finite fields. For every prime power $q$, a maximal curve over $\F_{q^2}$ of genus $g$ and Frobenius dimension $r\geq3$ satisfies $g\leq c_1(q+1,r)$ or $g=c_0(q+1,r)$, where $c_0$ and $c_1$ are the Castelnuovo and Halphen numbers. The proof combines sectional monodromy, Hilbert functions and the fundamental equivalence of divisors, with the required geometric containment established in arbitrary characteristic. For $r\geq4$, we describe the geometry above the Halphen bound: in the scroll case the surface is a rational normal cone, and its ruling is the unique geometric gonal pencil. The resulting tame and wild covers admit the classical descriptions as quotients of the Hermitian curve; the Veronese case yields the Fermat curve of degree $(q+1)/2$. Combining the genus dichotomy with an estimate of Arakelian, Tafazolian and Torres, we exclude an interval of length $q^2/24+O(q)$ from the full genus spectrum whenever $q\geq7$ and $3\nmid q$. Its lower endpoint $\lfloor(q^2-2q+5)/8\rfloor$ is attained by cyclic quotients of the Hermitian curve. Together with previous bounds, this confines the remaining genera above that endpoint to an interval containing $q/6+O(1)$ integers and at most three exceptional values.
\end{abstract}
\maketitle
\enlargethispage{5pt}
\section{Introduction}
Let $q$ be a power of a prime $p$ and let $X$ be a projective, nonsingular, geometrically irreducible curve of genus $g$ defined over $k=\F_{q^2}$. The curve $X$ is said to be maximal over $k$ if
\begin{equation}\label{eq:max}
 \#X(k)=q^2+1+2qg.
\end{equation}
The determination of the set
\[
 \M(q^2)=\{g\in\mathbb Z_{\geq 0}:\text{there exists a maximal curve of genus }g\text{ over }k\}
\]
is a classical problem in the theory of curves over finite fields. It is equivalent to determining the genera for which the maximal number $N_{q^2}(g)$ of rational points equals $q^2+1+2qg$. The broader problem of determining $N_\ell(g)$ was systematically developed by Serre in his 1985 course \cite{Serre}.

A basic tool, commonly attributed to Serre, is that a curve dominated over $k$ by a maximal curve is again maximal \cite[Proposition 6]{Lachaud}; many examples arise as quotients of the Hermitian curve. Ihara's bound \cite{Ihara} asserts that $g\leq q(q-1)/2$, with equality attained by the Hermitian curve. Fuhrmann and Torres \cite{FT} obtained the first large gap below this genus. Subsequently, Korchm\'aros and Torres \cite[Corollary~1]{KT} proved that
\begin{equation}\label{eq:classical}
 g\leq \left\lfloor\frac{q^2-q+4}{6}\right\rfloor,
 \qquad g=\left\lfloor\frac{(q-1)^2}{4}\right\rfloor,
 \quad\text{or}\quad g=\frac{q(q-1)}2.
\end{equation}
Their method exploits the geometry of the embedding afforded by the Frobenius linear series
\[
 \D=|(q+1)P_0|,\qquad P_0\in X(k).
\]
Throughout the paper,
\[
 r=\dim\D=h^0\bigl(X,\mathcal O_X((q+1)P_0)\bigr)-1
\]
is the Frobenius dimension of $X$. The series is very ample, so it identifies $X$ with a nondegenerate curve of degree $q+1$ in $\PP^r$ \cite{KTembed}.

For integers $d\geq1$ and $r\geq3$, write
\[
 d-1=m(r-1)+\epsilon,\qquad d-1=nr+\eta,
 \quad 0\leq\epsilon<r-1,\quad 0\leq\eta<r.
\]
We use the following conventions for the Castelnuovo and Halphen numbers:
\begin{align}
 c_0(d,r)&=\binom m2(r-1)+m\epsilon,\label{eq:c0}\\
 c_1(d,r)&=\binom n2 r+n(\eta+1)+\delta_{\eta,r-1},\label{eq:c1}
\end{align}
where $\delta$ is the Kronecker delta. Castelnuovo's bound, valid in arbitrary characteristic, asserts that the genus of a smooth nondegenerate curve of degree $d$ in $\PP^r$ is at most $c_0(d,r)$; see \cite[Section~2.1, Eq.~(3)]{KT}. For $r\geq4$, this bound also follows from the uniform-position and Hilbert-function arguments in Section~\ref{sec:halphen} below.

Korchm\'aros and Torres formulated a genus-gap conjecture in \cite[Conjecture~1]{KT}, using the Castelnuovo and Halphen numbers associated with a projective linear series. The parameters $d$ and $r$ refer to the degree and projective dimension of that series. For the natural series $\D$, these are $d=q+1$ and $r=\dim\D$. With this convention, the conjecture asserts that
\begin{equation}\label{eq:conj}
 g\leq c_1(q+1,r)\quad\text{or}\quad g=c_0(q+1,r).
\end{equation}
We prove this assertion for every prime power $q$. The case $r=3$ follows from the genus alternatives \eqref{eq:classical} proved in \cite[Corollary~1]{KT}. For $r\geq4$, two points require attention: an arbitrary-characteristic justification of the classical Halphen containment theorem at the threshold $d\geq2r+1$, and the consequences of maximality for a curve on a surface of minimal degree. The large-degree containment criterion stated in \cite[Lemma~3, p.~593]{KT} has the sufficient condition $d\geq B(r)$, where
\[
 B(r)=
 \begin{cases}
 36r,&4\leq r\leq6,\\
 288,&r=7,\\
 2^{r+1},&r\geq8.
 \end{cases}
\]
The numerical bound $c_1(d,r)$, the threshold $d\geq2r+1$ and the containment conclusion are classical \cite[Chapter III, Theorem 3.15(i), p.~99]{EHcurves}. We establish the form needed here in arbitrary characteristic using Kadets's sectional monodromy theorem \cite{Kadets} and the Hilbert-function argument of Eisenbud and Harris, with the steps needed in positive characteristic proved explicitly. Working at this threshold removes the auxiliary restriction $q+1\geq B(r)$ in our application to the Frobenius model. The second point uses the fundamental equivalence of divisors to control the rational fibers of the ruling.

\begin{theorem}\label{thm:main}
Let $X$ be a maximal curve over $\F_{q^2}$ of genus $g$ and Frobenius dimension $r\geq3$. Then
\[
 g\leq c_1(q+1,r)\quad\text{or}\quad g=c_0(q+1,r).
\]
If $r\geq4$ and $g>c_1(q+1,r)$, then $q\geq2r$ and the Frobenius model of $X$ lies on a unique geometrically integral surface of minimal degree in $\PP^r$. Moreover, either this surface is geometrically a rational normal scroll and $r-1$ divides $q$ or $q+1$, or $r=5$, $q$ is odd and the surface is geometrically a Veronese surface.
\end{theorem}
The dimension in Theorem~\ref{thm:main} is attached to the actual linear series. For example, the Giulietti--Korchm\'aros curve over $\F_{27^2}$ has genus $99$ \cite{GK}. At its rational point $P_\infty$, the Weierstrass semigroup is
\[
 H(P_\infty)=\langle21,27,28\rangle
\]
by \cite[Proposition 6.2]{GK}; see also \cite[Proposition 2.1]{BM}. The only nongaps at most $28$ are $0,21,27,28$, so $h^0(X,\mathcal O_X(28P_\infty))=4$ and its Frobenius dimension is $3$. Thus $99<c_1(28,3)=117$, in agreement with the theorem, although numerically
\[
 c_1(28,4)=85<99<108=c_0(28,4).
\]
This example illustrates why the dimension parameter must be tied to the linear series.

The same exclusion also applies to any base-point-free subseries of $\D$ of projective dimension $\rho\geq3$. Indeed, if $\rho<r$, write $q=n\rho+\eta$ with $0\leq\eta<\rho$. Equations~\eqref{eq:c0}--\eqref{eq:c1} give
\[
 c_1(q+1,\rho)-c_0(q+1,\rho+1)=n+\delta_{\eta,\rho-1}\geq0.
\]
Since the Castelnuovo number is nonincreasing in the ambient dimension,
\[
 g\leq c_0(q+1,r)\leq c_0(q+1,\rho+1)\leq c_1(q+1,\rho).
\]
If $\rho=r$, the subseries is the complete series and Theorem~\ref{thm:main} applies.

One application concerns the interval between the fourth-dimensional Halphen and Castelnuovo numbers. Combining Theorem~\ref{thm:main} with a St\"ohr--Voloch bound from \cite{ATT}, we obtain the following assertion without a restriction on Frobenius dimension.
\begin{theorem}\label{thm:gap}
Let $q\geq7$ be a prime power with $q\not\equiv0\pmod3$. Put
\[
 L_q=\left\lfloor\frac{q^2-2q+5}{8}\right\rfloor,
 \qquad U_q=\frac{q^2-2q+3}{6},\qquad G_q=\frac{(q-1)(q-2)}6.
\]
Then
\[
 \M(q^2)\cap(L_q,U_q)=
 \begin{cases}
 \varnothing,&q\equiv1\pmod3,\\
 \{G_q\},&q\equiv2\pmod3.
 \end{cases}
\]
\end{theorem}
The part of this interval above $G_q$ was already excluded by Arakelian, Tafazolian and Torres \cite[Corollary 2]{ATT}. For $q\equiv1\pmod3$ and $q\geq11$, the exclusion of the endpoint $G_q$ is also stated in \cite[Theorem~2(1)]{KT}; our proof establishes it independently of that result. For $q\equiv2\pmod3$ and $q\geq11$, the endpoint classification in \cite[Theorem~2(2)]{KT} characterizes the curve of genus $G_q$. Relative to these stated results, the additional interval excluded here is $(L_q,G_q)$. Its length is $q^2/24+O(q)$, since
\[
 G_q-\frac{q^2-2q+5}{8}=\frac{(q-7)(q+1)}{24}.
\]
For $q\equiv1\pmod3$, Theorem~\ref{thm:gap} gives the full empty interval $(L_q,U_q)$. Its lower endpoint is sharp: Proposition~\ref{prop:boundary} recalls cyclic quotients of the Hermitian curve of genus $L_q$ for every prime power $q\geq7$. When $3\nmid q$, every maximal curve of genus $L_q$ has Frobenius dimension four, and Corollary~\ref{cor:closed4} determines the spectrum with Frobenius dimension at least four on the closed interval $[L_q,\infty)$. Combining Theorem~\ref{thm:gap} with \eqref{eq:classical}, Corollary~\ref{cor:spectrumband} confines the remaining genera above $L_q$ to a short interval and at most three exceptional values. The short interval contains $q/6+O(1)$ integers, and every maximal curve with genus in it has Frobenius dimension three. Corollary~\ref{cor:4} also determines, in every characteristic, the part above $L_q$ of the spectrum with Frobenius dimension at least four. Corollary~\ref{cor:smallfields} records consequences over small fields, with the endpoint attribution discussed in Remark~\ref{rem:attribution}.

The case above the Halphen bound has further geometric consequences. The following theorem summarizes those proved in Sections~\ref{sec:structure} and~\ref{sec:classification}.

\begin{theorem}\label{thm:structure}
Let $X$ be maximal over $k=\F_{q^2}$, with Frobenius dimension $r\geq4$ and genus $g>c_1(q+1,r)$. Put $s=r-1$, and let $S$ be the unique surface in Theorem~\ref{thm:main}.
\begin{enumerate}
\item If $S$ is geometrically a scroll, then it is the split rational normal cone $S(0,s)$. Its ruling has degree $a\geq3$, where $sa\in\{q,q+1\}$, and is the unique geometric gonal pencil of $X$.
\item In the scroll case, if $sa=q+1$, then $X$ is $k$-isomorphic to the smooth projective model of $y^q+y=x^a$. At each of the $q+1$ ramification points of the ruling, the Weierstrass semigroup is $\langle a,q\rangle$.
\item In the scroll case, if $sa=q$, the ruling is an elementary abelian Galois cover. It has exactly one geometric ramification point $P$, which is rational, with Weierstrass semigroup $\langle a,q+1\rangle$ and lower ramification jump $q+1$. There is an affine equation $A(y)=D(t)$, where $A$ is separable and additive of degree $a$, all roots of $A$ belong to $k$, and $\deg D=q+1$.
\item If $S$ is geometrically a Veronese surface, then $r=5$, $q\geq11$ is odd, and $X$ is $k$-isomorphic to the Fermat curve of degree $(q+1)/2$.
\end{enumerate}
Conversely, each alternative occurs: (2) whenever $s\geq3$ divides $q+1$ and $(q+1)/s\geq3$; (3) whenever $s\geq3$ is a power of $p$ dividing $q$ and $q/s\geq3$; and (4) for every odd $q\geq11$.
\end{theorem}

The classification in part~(2) is due to Fuhrmann, Garcia and Torres \cite[Theorem 2.3]{FGT}; the genus hypothesis here forces the nongap condition in their theorem. Part~(4) uses the plane classification of Cossidente, Hirschfeld, Korchm\'aros and Torres \cite[Theorem 1.1]{CHKT}. In the wild case, the Hermitian-subfield conclusion for maximal additive covers is due to Garcia and \"Ozbudak \cite{GO}. The contribution here is to derive the additive-cover hypotheses in part~(3) from the geometry above the Halphen bound. Proposition~\ref{prop:wildnormalform} then gives a self-contained proof of the quotient description through Artin--Schreier subcovers, with the changes of generators made explicit; see Remark~\ref{rem:wildnormal}. Proposition~\ref{prop:wildexamples} records the Frobenius dimensions of these classical quotients. For $s=3$ these are the curves of genus $q(q-3)/6$ studied by Abd\'on and Torres \cite[Section 1, equation (1.2)]{AT}. As a further consequence, for $q\equiv2\pmod3$ and $q\geq8$ the curve $y^q+y=x^{(q+1)/3}$ is the unique maximal curve of genus $(q-1)(q-2)/6$ (Corollary~\ref{cor:Gq}). Over $\F_{p^2}$ for a prime $p\geq11$, the wild case is impossible. We obtain a complete list, consisting of the curves $y^p+y=x^a$ with $a\mid p+1$ and $3\leq a\leq(p+1)/3$, together with the Fermat curve of degree $(p+1)/2$. The number of $\F_{p^2}$-isomorphism classes with $r\geq4$ and $g>c_1(p+1,r)$ is therefore $\tau(p+1)-3$, where each curve is tested at its own Frobenius dimension and $\tau$ denotes the divisor-counting function.

The paper is organized as follows. Section~2 recalls the fundamental equivalence and the geometry of surfaces of minimal degree. In Section~3 we establish the required Halphen bound in arbitrary characteristic, including the case of a singular scroll. Section~4 studies the ruling morphism. Section~5 proves Theorem~\ref{thm:main} and records its ramification consequences. Section~\ref{sec:structure} determines the structure of the scroll case, including gonality and the wild Galois cover. Section~\ref{sec:classification} classifies the tame curves, identifies the wild curves as Hermitian quotients, treats the Veronese alternative and gives restrictions on the Frobenius dimension. Section~\ref{sec:spectrum} proves the genus-spectrum results and the sharpness of their lower endpoint.

\section{Preliminaries}\label{sec:preliminaries}
Throughout this section, $X$ is a maximal curve over $k=\F_{q^2}$, and $\D$ and $r$ have the meaning fixed in the introduction. Fix $P_0\in X(k)$. Let $\bar k$ be an algebraic closure of $k$, and denote by $\Phi$ the $q^2$-power Frobenius on geometric points of a variety over $k$. Unless otherwise stated, intersection numbers and geometric fibers are considered after base change to $\bar k$.

For a divisor $D$ defined over $k$, write
\[
 L(D)=H^0(X,\mathcal O_X(D)),\qquad \ell(D)=\dim_k L(D).
\]
Formation of these spaces commutes with extension of the ground field:
\[
 H^0(X_{\bar k},\mathcal O_{X_{\bar k}}(D_{\bar k}))
 \simeq L(D)\otimes_k\bar k.
\]
For a projective subscheme $Z$, write $I_Z(2)$ for the vector space of quadratic forms vanishing on $Z$.

We recall the following classical facts from \cite[Eq.~(1.2), Lemma~2.3 and Theorems~2.5 and~3.4]{KTembed}.
\begin{lemma}[Fundamental equivalence and natural embedding]\label{lem:frob}
For every $P\in X(\bar k)$ one has
\begin{equation}\label{eq:frob}
 qP+\Phi(P)\sim(q+1)P_0.
\end{equation}
The complete linear series $\D$ is independent of the choice of $P_0\in X(k)$ and defines a closed embedding identifying $X$ with a linearly normal nondegenerate curve of degree $q+1$ in $\PP^r_k$. For every $P\in X(\bar k)$ there is a unique hyperplane $\Pi_P$ over $\bar k$ with
\begin{equation}\label{eq:hyper}
 \Pi_P|_X=qP+\Phi(P).
\end{equation}
If $P\in X(k)$, then $\Pi_P$ is defined over $k$ and $\Pi_P|_X=(q+1)P$.

For every $k$-basis $f_0,\ldots,f_r$ of $L((q+1)P_0)$, there is a nonzero Hermitian matrix $A=(a_{ij})\in M_{r+1}(k)$ such that
\[
 a_{ji}=a_{ij}^{q},\qquad
 \sum_{i,j=0}^{r}a_{ij}f_i^{q}f_j=0.
\]
The matrix $A$ may be singular.
\end{lemma}

Recall that a geometrically integral nondegenerate surface of degree $r-1$ in $\PP^r$ is a surface of minimal degree. For $r\geq4$, such a surface is, over $\bar k$, either a rational normal scroll $S(u,v)$, where $0\leq u\leq v$ and $u+v=r-1$, or, when $r=5$, a Veronese surface. The scroll $S(0,r-1)$ is the cone over a rational normal curve; the scroll is smooth when $u>0$. Each of these surfaces has homogeneous ideal generated by quadrics. These facts hold in arbitrary characteristic; see \cite{EHminimal,EGHP}.

\begin{lemma}\label{lem:unique}
Let $C\subset\PP^r_k$ be a geometrically integral nondegenerate curve of degree $d>2(r-1)$. If $C_{\bar k}$ is contained in a surface $S$ of minimal degree, then $S$ is unique and descends to $k$. Moreover,
\[
 I_{C_{\bar k}}(2)=I_S(2),
\]
and $S$ is cut out scheme-theoretically by the quadrics containing $C_{\bar k}$.
\end{lemma}
\begin{proof}
Let $Q$ be any quadric containing $C_{\bar k}$. If $Q$ does not contain $S$, then, since $S$ is integral, its intersection with $S$ is an effective Cartier divisor of degree $2(r-1)$. Since this divisor contains $C_{\bar k}$, its degree is at least $d$, a contradiction. Hence
\[
 I_{C_{\bar k}}(2)=I_S(2).
\]
The ideal of $S$ is generated by its degree-two part, so this equality determines $S$ scheme-theoretically and proves uniqueness. Finally,
\[
 I_{C_{\bar k}}(2)=I_C(2)\otimes_k\bar k,
\]
so the quadrics defining $S$ are obtained by scalar extension from $k$. Their common zero scheme over $k$ has base change $S$, proving descent.
\end{proof}

\section{A Halphen bound in arbitrary characteristic}\label{sec:halphen}
We give a proof, valid in arbitrary characteristic, of the Halphen containment theorem needed below. The numerical bound and the threshold $d\geq2r+1$ are classical \cite[Chapter III, Theorem 3.15(i), p.~99]{EHcurves}. The proof combines Kadets's sectional monodromy theorem with the Hilbert-function and determinantal arguments of \cite[Chapter III, Propositions 3.19--3.20]{EHcurves}. In the proof of \cite[Chapter III, Lemma 3.21, p.~107]{EHcurves}, the base-point estimates are obtained by passing to a smooth general proper transform. Lemma~\ref{lem:base} proves the estimates needed here without assuming smoothness of a general moving member, and Lemma~\ref{lem:ellipticHF} applies them on the standard smooth model of the scroll, including the cone case. Throughout this section the ground field $K$ is algebraically closed.

For a reduced finite set $\Gamma\subset\PP^n$, write $h_\Gamma(j)$ for the rank of the evaluation map on forms of degree $j$. We say that $\Gamma$ is in uniform position if, for every subset $Z\subseteq\Gamma$ and every $j\geq0$,
\[
 h_Z(j)=\min\{|Z|,h_\Gamma(j)\}.
\]
If $\Gamma$ is in uniform position and spans $\PP^n$, then it is in linear general position. Moreover, for a set $\Gamma$ in uniform position and integers $i,j\geq0$,
\begin{equation}\label{eq:uppgrowth}
 h_\Gamma(i+j)\geq\min\{|\Gamma|,h_\Gamma(i)+h_\Gamma(j)-1\}.
\end{equation}
These are statements about evaluations on finite sets and hold in any characteristic (see \cite[Chapter III, Corollary 3.5, pp.~86--87]{EHcurves}). For a projective curve $C\subset\PP^r$ with homogeneous ideal $I_C$, write
\[
 h_C(j)=\dim_K\bigl(K[x_0,\ldots,x_r]/I_C\bigr)_j
\]
for its homogeneous-coordinate Hilbert function. If $\Gamma$ is a general hyperplane section of a smooth integral nondegenerate curve $C\subset\PP^r$ of degree $d$, then
\begin{equation}\label{eq:hilbertgenus}
 g(C)\leq\sum_{j\geq1}(d-h_\Gamma(j)).
\end{equation}
Indeed, multiplication by a hyperplane equation in the homogeneous coordinate ring of $C$ gives $h_C(j)-h_C(j-1)\geq h_\Gamma(j)$; summing and using the Hilbert polynomial yields the inequality.

\begin{lemma}\label{lem:upp}
Let $C\subset\PP^r$ be a smooth integral nondegenerate curve of degree $d$, with $r\geq4$. Then a general hyperplane section of $C$ is in uniform position.
\end{lemma}
\begin{proof}
A smooth strange curve is either a line or, in characteristic two, a conic (see \cite[Introduction]{Kadets}); both possibilities are excluded by nondegeneracy in $\PP^r$ with $r\geq4$. By \cite[Theorem 1.4]{Kadets}, the sectional monodromy group contains the alternating group on $d$ letters: both exceptional alternatives in that theorem require ambient dimension three. The alternating group is transitive on subsets of each fixed cardinality, since $d\geq r\geq4$. Consequently the evaluation maps for subsets of a given size have the same rank over a geometric generic hyperplane. This rank is the minimum of that size and the rank for the entire section, as follows by choosing a maximal independent subset of evaluation functionals. The conclusion holds on a nonempty open subset of the dual space by semicontinuity, using the finite \'etale covers parameterizing subsets of a transverse hyperplane section. Only finitely many degrees need be considered, because evaluation on $d$ distinct points is surjective in degree at least $d-1$.
\end{proof}

\begin{remark*}
The uniform position principle in positive characteristic was treated by Rathmann \cite{Rathmann}, whose results are used in \cite[Lemma~3]{KT}. As recorded in \cite[Remark 1.3]{Kadets}, G.~Jones observed that the list of triply transitive groups in \cite[Theorem 2.4]{Rathmann} is incomplete. We use \cite[Theorem 1.4]{Kadets} for the monodromy statement needed here. The corrigendum \cite{KadetsCorr} concerns Theorem 1.6 of \cite{Kadets}, namely the generic trinomial $x^9+ax^2+b$ in characteristic seven; it does not change Theorem 1.4.
\end{remark*}

\begin{lemma}\label{lem:base}
Let $Y$ be a smooth projective integral surface, and let $W\subseteq H^0(Y,\mathcal O_Y(E))$ have dimension $t+1$, where $t\geq1$. Suppose that the associated linear system has no fixed components, and let $e$ be the number of its distinct base points. Then $e\leq E^2$. If its general member is integral, then either
\begin{equation}\label{eq:baseRR}
 e\leq E^2-p_a(E)-t+1
 \qquad\text{or}\qquad
 e\leq E^2-2t+2.
\end{equation}
If $t\geq2$ and the general member is not integral, then $e\leq E^2/4$.
\end{lemma}
\begin{proof}
Two general members have no common component, so their intersection multiplicities give $e\leq E^2$.

Suppose first that a general member $A$ is integral, not necessarily smooth. Let $Z\subset A$ be the reduced set of base points and put $\mathcal G=\mathcal I_{Z,A}\otimes\mathcal O_A(E)$. This is a torsion-free sheaf of rank one. Since $H^0(Y,\mathcal O_Y)$ consists of constants, the kernel of restriction of $W$ to $A$ is the one-dimensional space spanned by its defining section. Hence $h^0(A,\mathcal G)\geq t$ and $\deg\mathcal G=E^2-e$, where degree is defined using Euler characteristic. The integral Cartier divisor $A$ is Gorenstein. If $h^1(\mathcal G)=0$, Riemann--Roch gives the first inequality in \eqref{eq:baseRR}. Otherwise, Serre duality and the multiplication pairing
\[
 H^0(\mathcal G)\otimes\operatorname{Hom}(\mathcal G,\omega_A)
 \longrightarrow H^0(\omega_A)
\]
give $h^0(\mathcal G)+h^1(\mathcal G)-1\leq p_a(A)$ by the Hopf lemma: the pairing is nonzero on pairs of nonzero vectors, as is seen at the generic point of the integral curve. Together with Riemann--Roch this gives $2h^0(\mathcal G)\leq\deg\mathcal G+2$, and hence the second inequality. If $p_a(A)=0$, necessarily $h^1(\mathcal G)=0$ when $h^0(\mathcal G)>0$ by the same pairing.

Now assume $t\geq2$ and the general member is not integral. If the image of the rational map defined by $W$ has dimension two, Bertini's irreducibility theorem (not its smoothness assertion) implies that the support of a general member is irreducible; see \cite[Theorem 3.4.10]{FOV}. Nonintegrality then means that this member is a multiple of its reduced support with multiplicity at least two. It has multiplicity at least two at each base point.

If the image is a curve, resolve all base points by successive point blowups, so that the transformed system is base-point-free, and write $\psi:Y'\to B\subset\PP^t$ for the resulting morphism to its image. The nondegenerate integral curve $B$ has degree $b\geq t\geq2$. A general hyperplane meets $B$ at $b$ distinct points in its smooth locus. For each original base point $z$, at least one exceptional curve above $z$ maps onto $B$: otherwise the image of the exceptional fiber is finite, and a general hyperplane pullback on $Y'$ misses this fiber. This contradicts the fact that the strict transform of a general member meets the exceptional fiber above $z$: by properness, its image contains the support of the original member, including $z$. Thus each of the $b$ fibers over the hyperplane section of $B$ meets the exceptional fiber above $z$. By avoiding the finitely many images of exceptional curves contracted by $\psi$, these fiber divisors have no exceptional components. Their pushforwards to $Y$ are nonzero effective divisors through $z$. They have no common components, since they are images of distinct fibers under a birational morphism. Hence a general member has multiplicity at least two at every base point. Intersecting two general members gives $E^2\geq4e$ in both cases.
\end{proof}

\begin{lemma}\label{lem:scrollconstruction}
Let $n\geq3$, let $m\in\{1,2\}$, and let $\Gamma\subset\PP^n$ consist of
$d\geq2n+2m+1$ points in uniform position, spanning $\PP^n$. If
$h_\Gamma(2)\leq2n+m$, then $\Gamma$ is contained in a rational normal
scroll of dimension $m$ and degree $n-m+1$. For $m=1$, this is a rational
normal curve. The assertion holds in arbitrary characteristic.
\end{lemma}
\begin{proof}
We give the determinantal proof of \cite[Chapter III, Proposition 3.19]{EHcurves},
making its characteristic independence explicit. Label the points
$p_1,\ldots,p_d$ and put
$\Lambda=\langle p_1,\ldots,p_{n-1}\rangle$.
Linear general position gives $\dim\Lambda=n-2$.
The quadrics through $\Lambda$ form a vector space of dimension $2n+1$.
Imposing vanishing also at $p_n,\ldots,p_{2n+m}$ gives at least
$\ell=n-m$ independent quadrics $Q_1,\ldots,Q_\ell$ through $\Gamma\cup\Lambda$:
uniform position ensures that a quadric through these $2n+m$ points
vanishes on all of $\Gamma$.

Let $L_0=0$ be the hyperplane spanned by $p_1,\ldots,p_n$.
Let $M_0=0$ be the hyperplane spanned by $p_1,\ldots,p_{n-1},p_{n+1}$.
Their common zero set is $\Lambda$, and we may write
\[
 Q_i=L_0M_i-M_0L_i\qquad(1\leq i\leq\ell).
\]
For every $(b_0,b_1)\neq(0,0)$, the $\ell+1$ forms
$b_0L_i+b_1M_i$, $0\leq i\leq\ell$, are independent.
Indeed, a dependence would give
$b_0L+b_1M=c(b_0L_0+b_1M_0)$, where
$L=\sum_{i=1}^\ell c_iL_i$, $M=\sum_{i=1}^\ell c_iM_i$ and some $c_i\neq0$.
The nonzero quadric $Q=\sum c_iQ_i$ would then factor as
\[
 Q=
 \begin{cases}
 (cL_0-L)\bigl(M_0+(b_0/b_1)L_0\bigr),&b_1\neq0,\\
 L_0(M-cM_0),&b_1=0.
 \end{cases}
\]
This is impossible: a union of two hyperplanes contains at most $2n$
points of $\Gamma$. The factorization is valid also in characteristic two.

Let $S$ be the reduced locus where the matrix with columns
$(L_i,M_i)^{\mathsf t}$, $0\leq i\leq\ell$, has rank at most one.
Every $p_j$ with $j\geq n$ belongs to $S$, since it lies outside $\Lambda$
and all the $Q_i$ vanish there. Also $L_i(p_n)=0$ for $i\geq1$.
The restrictions of $L_1,\ldots,L_\ell$ to $\Lambda$ are independent:
a dependence would vanish also at $p_n$ and hence be a multiple of $L_0$, contradicting the independence
of $L_0,\ldots,L_\ell$. After reordering the first $n-1$ points and changing
the basis of the $Q_i$, we may therefore arrange
$L_i(p_j)=\delta_{ij}$ for $1\leq i,j\leq\ell$.
Each remaining minor $L_iM_j-M_iL_j$, $1\leq i<j\leq\ell$, vanishes at
the $d-n+1$ points outside $\Lambda$ and at the $\ell-2$ points $p_a$
with $1\leq a\leq\ell$, $a\notin\{i,j\}$.
Since $d-m-1\geq2n+m$, uniform position forces this minor to vanish
on all of $\Gamma$. When $\ell=1$, in particular when $(n,m)=(3,2)$,
there are no remaining minors. Thus $\Gamma\subset S$ in every case.

The row independence proved above gives a surjective bundle map on $\PP^1$,
\[
 \mathcal O_{\PP^1}^{\,n+1}
 \longrightarrow\mathcal O_{\PP^1}(1)^{\,\ell+1},
 \qquad x\longmapsto
 \bigl(b_0L_i(x)+b_1M_i(x)\bigr)_{i=0}^\ell.
\]
Its kernel $\mathcal E$ has rank $m$ and degree $-(n-m+1)$.
By the Birkhoff--Grothendieck theorem, write
$\mathcal E=\bigoplus_{a=1}^m\mathcal O(-u_a)$;
the inclusion in a trivial bundle implies $u_a\geq0$, and
$\sum u_a=n-m+1$. The incidence variety of pairs $([b_0:b_1],x)$
satisfying these equations is the bundle of lines in $\mathcal E$;
its image in $\PP^n$ is $S$.
Because $S$ contains the spanning set $\Gamma$, the coordinate sections
are independent in $H^0(\mathcal E^\vee)$.
This space has dimension $\sum(u_a+1)=n+1$, so they form its full space
of sections. The image is consequently the standard rational normal
scroll associated with $\bigoplus\mathcal O(u_a)$, of dimension $m$
and degree $\sum u_a=n-m+1$.
\end{proof}

\begin{lemma}\label{lem:ellipticHF}
Let $n\geq3$ and let $\Gamma\subset\PP^n$ consist of $d\geq2n+5$ points in uniform position, spanning $\PP^n$. If $h_\Gamma(2)=2n+2$, then, for every $j\geq1$,
\begin{equation}\label{eq:ellHF}
 h_\Gamma(j)\geq
 \begin{cases}
 (n+1)j,&(n+1)j<d,\\
 d-1,&(n+1)j=d,\\
 d,&(n+1)j>d.
 \end{cases}
\end{equation}
\end{lemma}
\begin{proof}
By Lemma~\ref{lem:scrollconstruction} with $m=2$, $\Gamma$ is contained in a rational normal surface scroll $S$ of degree $n-1$. Work on its standard smooth model $Y=\PP(\mathcal O(u)\oplus\mathcal O(v))$ with $0\leq u\leq v$, $u+v=n-1$. Denote the tautological class by $H$ and the fiber by $F$. Then
\[
 H^2=n-1,\quad HF=1,\quad F^2=0,\quad K_Y=-2H+(n-3)F.
\]
The tautological map $\pi:Y\to S$ is an isomorphism when $u>0$. When $u=0$, it contracts exactly the exceptional section $B_0=H-(n-1)F$. Choose a lift of each point of $\Gamma$; if the vertex belongs to $\Gamma$, choose any lift on $B_0$ for the time being.

The restriction of quadratic forms in $\PP^n$ to $H^0(Y,2H)$ is surjective: in the split bundle description, the three summands have degrees $2u,u+v,2v$, and products of binary forms span all three spaces. In particular $h^0(Y,2H)=3n$. Quadrics through $\Gamma$ induce a system of projective dimension $t=n-3$ on $Y$. Denote its fixed divisor by $D_0$ and its moving system by $W$, of class $E$. All chosen lifts are base points of the original system. Write
\[
 E\sim\alpha H+\beta F,\qquad D_0\sim(2-\alpha)H-\beta F,
 \qquad 0\leq\alpha\leq2.
\]
The bounds on $\alpha$ follow by intersecting the two effective classes with a general fiber. If $t=0$, take $E=0$ and $D_0$ to be the entire divisor. Otherwise the moving system has no fixed components, so its class $E$ is nef. Let $e$ count its distinct base points and $f_0$ the chosen lifts on $D_0$; then $d\leq e+f_0$.

\smallskip\noindent\textit{Case 1: $\alpha=2$.}
Here $\beta\leq0$, and $D_0$ is a sum of $-\beta$ fibers, so $f_0\leq-2\beta$ by linear general position. Also
\[
 E^2=4(n-1)+4\beta,\qquad p_a(E)=n-2+\beta.
\]
If $t=1$ (so $n=4$), the elementary bound $e\leq E^2$ gives $d\leq12+2\beta\leq12<2n+5$. For $t\geq2$, Lemma~\ref{lem:base} gives one of the three bounds
\[
 e\leq n-1+\beta,\qquad e\leq2n+2+3\beta,
 \qquad e\leq2n+4+4\beta.
\]
In the first, nefness gives $E^2\geq0$ and hence $\beta\geq-(n-1)$, so $e+f_0\leq2n-2$. In the other two, $e+f_0\leq2n+2$ or $2n+4$. All contradict $d\geq2n+5$.

\smallskip\noindent\textit{Case 2: $\alpha=1$, $\beta\geq0$.}
The support of $D_0$ consists of a section and possibly fibers; its image is connected (possibly a point) and has degree at most $n-1-\beta$. A connected reduced curve of degree $h$ spans a space of dimension at most $h$: this follows by ordering its irreducible components along a connected incidence graph and using the degree bound for the span of each component. Hence the image of $D_0$ spans a proper linear subspace, and $f_0\leq n-\beta$, with $0\leq\beta\leq n-1$. Now $E^2=n-1+2\beta$ and $p_a(E)=0$. For $n=4$, $e+f_0\leq2n-1+\beta\leq3n-2=10$. For $n\geq5$, Lemma~\ref{lem:base} gives
\[
 e\leq(n-1+2\beta)/4,\qquad e\leq2\beta+3,
 \qquad\text{or}\qquad e\leq2\beta-n+7.
\]
Adding $f_0\leq n-\beta$ gives, respectively, at most $2n$, $2n+2$, and $n+6\leq2n+4$. Again there is a contradiction.

\smallskip\noindent\textit{Case 3: $\alpha=1$, $\beta<0$.}
The section $H-vF$ is effective and intersects $E$ in $u+\beta$, which must be nonnegative by nefness. Thus
\[
 h^0(Y,E)=u+\beta+1+v+\beta+1=n+1+2\beta.
\]
Since $h^0(Y,E)\geq t+1=n-2$, we have $\beta\geq-1$, so $\beta=-1$ and $u\geq1$. If $t=1$, $e\leq E^2=1$. If $t\geq2$, the general member is integral: otherwise the argument of Lemma~\ref{lem:base} shows that it is either a multiple of an irreducible support or is the sum of $b\geq2$ fibers of a map to a curve. The former is incompatible with $E\cdot F=1$. In the latter, the fiber divisors are numerically equivalent on the resolved surface. By the projection formula, their pushforwards have the same intersection number $\mu\geq0$ with $F$, where $\mu$ is an integer. This would give $1=E\cdot F=b\mu$, a contradiction. Thus the general member is integral, of arithmetic genus zero. The first inequality in \eqref{eq:baseRR} gives $e\leq(n-3)-(n-3)+1=1$.
Consequently at least $d-1$ points of $\Gamma$ lie in the image of $D_0\sim H+F$. The space of restrictions of quadrics to $D_0$ has dimension at most
\[
 h^0(Y,2H)-h^0(Y,H-F)=3n-(n-1)=2n+1.
\]
Here the last dimension follows directly from the split bundle. Since $d-1\geq2n+4$, this contradicts uniform position and $h_\Gamma(2)=2n+2$.

\smallskip\noindent\textit{Case 4: $\alpha=0$.}
Here $E\sim\beta F$, and the moving system is pulled back from a subsystem on $\PP^1$. It is base-point-free, since a common zero on the base would give a fixed fiber. Therefore all chosen lifts belong to $D_0$. Moreover $\beta\geq t=n-3$. Every section of $\mathcal O_Y(\beta F)$, multiplied by the section defining $D_0$, is a section of $2H$ vanishing on the lifts. By surjectivity of restriction, it is induced by a quadric through $\Gamma$. Consequently $\beta+1\leq t+1$ and $\beta=n-3$. This also holds for $t=0$. We conclude that
\begin{equation}\label{eq:anti}
 D_0\sim2H-(n-3)F=-K_Y,\qquad H\cdot D_0=n+1.
\end{equation}

We describe the components of this divisor, taking account of the cone case. A positive-degree component of the image of $D_0$ which is contained in a hyperplane can contain at most its degree plus one points of $\Gamma$, hence at most twice its degree. If every positive-degree component were degenerate, the number of points of $\Gamma$ would be at most $2(n+1)+1$ (the additional point allows for a contracted exceptional section). This contradicts $d\geq2n+5$. There is therefore a nondegenerate integral image component of degree at least $n$. If its degree is $n$, it is a rational normal curve and imposes $2n+1$ conditions on quadrics. Uniform position allows at most $2n+1$ points of $\Gamma$ on it. The remaining positive degree is at most one and contributes at most two points, with at most one additional vertex. This would give $d\leq2n+4$, a contradiction.

Thus one integral component $M$ on $Y$ has image of degree $n+1$, with multiplicity one, and there are no other positive-degree components. Either $D_0=M$ or $D_0=M+B_0$ in the cone case. Indeed, the fiber coefficient $D_0\cdot F=2$ and $M\cdot F\geq1$ allow at most one exceptional section. In the latter case $M\sim H+2F$ is a smooth section, and $M\cdot B_0=2$. If the vertex belongs to $\Gamma$, every pulled-back quadric through $\Gamma$ vanishes on $B_0$, so $B_0$ is a fixed component and $D_0=M+B_0$. The equality $M\cdot B_0=2$ then shows that $M\cap B_0$ is nonempty. Thus all points of $\Gamma$ can be lifted to $M$, choosing one point of this intersection for the vertex if necessary.

It remains to compute the required ranks. For $j\geq1$, the restriction
\[
 H^0(\PP^n,\mathcal O(j))\longrightarrow H^0(D_0,\mathcal O_{D_0}(jH))
\]
is surjective. Indeed, products of binary forms show surjectivity onto $H^0(Y,jH)$ as above, and
\[
 H^1(Y,(j-2)H+(n-3)F)=0.
\]
For $j=1$ the latter vanishing follows from relative degree $-1$; for $j\geq2$ the split-bundle pushforward consists of line bundles of nonnegative degrees on $\PP^1$, with vanishing higher direct image.

If $D_0=M$ is integral, adjunction gives $\omega_M\simeq\mathcal O_M$ and $p_a(M)=1$. For $L=\mathcal O_M(jH)$ of degree $h=(n+1)j>0$, Riemann--Roch and duality give $h^0(L)=h$. The rank of evaluation at the chosen reduced set $Z$ of $d$ points is $h^0(L)-h^0(\mathcal I_{Z,M}L)$. If $d>h$, the latter sheaf has negative degree and no sections. If $d=h$, it has degree zero and at most one section. If $d<h$, it has positive degree and $H^1$ vanishes, since a nonzero morphism from this rank-one torsion-free sheaf to $\mathcal O_M$ would be injective and force its degree to be nonpositive. These facts give \eqref{eq:ellHF}.

If $D_0=M+B_0$, sections of $\mathcal O_{D_0}(jH)$ correspond to sections of $\mathcal O_M(h)$ on $M\simeq\PP^1$ whose restriction to the length-two intersection $M\cap B_0$ comes from a constant section on $B_0$; this is one linear condition, since $h\geq1$. Thus their dimension is $h$. When $d>h$, evaluation is injective, and when $d=h$, its kernel has dimension at most one. When $d<h$, prescribe the $d$ values at the chosen lifts. At most one chosen lift lies in $M\cap B_0$, since this entire intersection maps to the vertex and the points of $\Gamma$ are distinct. We can therefore choose a constant section on $B_0$ compatible with the prescribed value at that lift, if present. The union of the chosen lifts and $M\cap B_0$ has length at most $d+2\leq h+1$, so interpolation on $\PP^1$ realizes the prescription. This includes the possibility of a nonreduced length-two intersection. Hence evaluation is surjective. The three bounds in \eqref{eq:ellHF} follow in this case as well.
\end{proof}

\begin{theorem}\label{thm:halphen}
Let $C\subset\PP^r$ be a smooth integral linearly normal nondegenerate curve of degree $d\geq2r+1$, with $r\geq4$. If $g(C)>c_1(d,r)$, then $C$ is contained in a unique integral surface $S$ of degree $r-1$. Moreover, $S$ is cut out scheme-theoretically by the quadrics containing $C$, and
\[
 h^0(\PP^r,\mathcal I_C(2))=\binom{r-1}{2}.
\]
No restriction on the characteristic is imposed.
\end{theorem}
\begin{proof}
Take a general hyperplane section $\Gamma$; by Lemma~\ref{lem:upp} it is in uniform position. It spans the hyperplane, since a second independent linear form vanishing on the entire section would have the same divisor on $C$ as the hyperplane form and thus be proportional on $C$. In particular $h_\Gamma(1)=r$ and $h_\Gamma(2)\geq2r-1$ by \eqref{eq:uppgrowth}.

If $h_\Gamma(2)\geq2r+1$, repeated use of \eqref{eq:uppgrowth} yields $h_\Gamma(2i)\geq\min(d,2ir+1)$ and $h_\Gamma(2i+1)\geq\min(d,(2i+1)r)$. Inserting in \eqref{eq:hilbertgenus} gives $g\leq c_1(d,r)$, since
\begin{equation}\label{eq:c1sum}
 c_1(d,r)=\sum_{j\geq1}\max(0,d-jr)+\mathbf 1_{r\mid d}.
\end{equation}
If $h_\Gamma(2)=2r$ and $d=2r+1$ or $2r+2$, \eqref{eq:uppgrowth} gives $h_\Gamma(3)=d$ and $g\leq2d-3r=c_1(d,r)$. For $d\geq2r+3$, apply Lemma~\ref{lem:ellipticHF} with $n=r-1$. Its Hilbert function bound, together with \eqref{eq:c1sum}, again gives $g\leq c_1(d,r)$.

Therefore $h_\Gamma(2)=2r-1$. Apply Lemma~\ref{lem:scrollconstruction} with $n=r-1$ and $m=1$, using $d\geq2r+1$. Thus $\Gamma$ lies on a rational normal curve $R$ of degree $r-1$. A quadric through $\Gamma$ contains $R$, since $d>2(r-1)$, and the ideal of $R$ is generated by quadrics. Hence $R$ is the scheme cut out by the quadrics through $\Gamma$.

Let $H\simeq\PP^{r-1}$ be the chosen general hyperplane. The restriction sequence is
\[
 0\longrightarrow\mathcal I_C(1)
 \longrightarrow\mathcal I_C(2)
 \longrightarrow\mathcal I_{\Gamma,H}(2)
 \longrightarrow0.
\]
Nondegeneracy gives $H^0(\mathcal I_C(1))=0$, and linear normality gives $H^1(\mathcal I_C(1))=0$. Thus restriction induces an isomorphism on the spaces of quadrics. In particular, if $B$ is the base scheme of the quadrics through $C$, then $B\cap H=R$ scheme-theoretically.

Since $B$ depends only on $C$, we may choose $H$ generally also with respect to all components of $B$. The equality $B\cap H=R$ implies that $B$ has dimension two. Every two-dimensional component has a one-dimensional section supported on $R$. There cannot be two distinct such components: their intersection has dimension at most one, so its section by a general hyperplane cannot contain $R$. Let $S$ be the unique surface component with its reduced structure. Then $S\cap H$ is a closed subscheme of the reduced integral curve $R$ with the same support, and hence equals $R$ scheme-theoretically. In particular $\deg S=r-1$. If $C$ were not contained in $S$, the intersection $C\cap S$ would be finite. A general hyperplane avoiding that finite set would contradict
\[
 \Gamma=C\cap H\subseteq R=S\cap H.
\]
Hence $C\subset S$. Lemma~\ref{lem:unique} now proves uniqueness and the assertion about the quadrics. Finally, the restriction isomorphism and $h_\Gamma(2)=2r-1$ give
\[
 h^0(\PP^r,\mathcal I_C(2))
 =\binom{r+1}{2}-(2r-1)
 =\binom{r-1}{2}.
\]
\end{proof}

\begin{remark*}
Linear normality is automatic under the numerical hypotheses of Theorem~\ref{thm:halphen}. Indeed, if the embedding given by a subseries of $L=\mathcal O_C(1)$ were incomplete, the complete very ample series $|L|$ would embed $C$ in $\PP^{r'}$ with $r'\geq r+1$. Castelnuovo's bound would give $g\leq c_0(d,r')\leq c_0(d,r+1)$. Writing $d-1=nr+\eta$, with $0\leq\eta<r$, we have
\[
 c_1(d,r)-c_0(d,r+1)=n+\delta_{\eta,r-1}>0,
\]
contrary to $g>c_1(d,r)$.
\end{remark*}

\section{Maximal curves on rational normal scrolls}
Let $S\subset\PP^r_k$ be a surface which is geometrically a rational normal scroll, with $r\geq4$, and put $s=r-1\geq3$. Suppose that the Frobenius model of $X$ is contained in $S$. We first construct the ruling over $k$, including the case where $S$ is a cone and $X$ passes through its vertex.

\begin{lemma}\label{lem:resolution}
There are a smooth projective surface $Y$ over $k$, a morphism $\pi:Y\to S$, and a ruling $\rho:Y\to\PP^1_k$ such that:
\begin{enumerate}
\item over $\bar k$, $Y$ is the projective bundle $\PP(\mathcal O(u)\oplus\mathcal O(v))$ over $\PP^1$, where $0\leq u\leq v$ and $u+v=s$;
\item over $\bar k$, $\pi$ is the tautological morphism of this projective bundle. It is an isomorphism if $S$ is smooth; otherwise it is the blow-up of the vertex of the cone, contracting the section corresponding to the quotient onto $\mathcal O$;
\item the strict transform $\widetilde X$ maps isomorphically onto $X$. The restriction of $\rho$ defines a morphism $f:X\to\PP^1_k$;
\item if a hyperplane $\Pi$ contains the ruling line corresponding to $T\in\PP^1(\bar k)$, then
\begin{equation}\label{eq:fiberdiv}
 f^*(T)\leq \Pi|_X.
\end{equation}
\end{enumerate}
\end{lemma}
\begin{proof}
Over $\bar k$ the standard resolution of the scroll is
$\PP(\mathcal O(u)\oplus\mathcal O(v))$, where
$0\leq u\leq v$ and $u+v=s$. In the smooth case $u>0$,
and the ruling fibers form the unique covering family of lines.
Indeed, a line which is not a fiber induces a morphism of degree $e\geq1$
to the base and a quotient
$\mathcal O(eu)\oplus\mathcal O(ev)\twoheadrightarrow\mathcal O(1)$.
Thus $eu\leq1$, so $e=u=1$; since $s\geq3$, one has $v>1$,
and the only non-fiber line is the directrix defined by the quotient onto
$\mathcal O(1)$. In the cone case the vertex is the unique geometric
singular point, hence is $k$-rational, and the generator lines are again
the unique covering family of lines. Set $Y=S$ in the smooth case and
let $Y$ be the blow-up of the vertex otherwise. This construction and
the morphism $\pi:Y\to S$ are defined over $k$; over $\bar k$ the
blow-up is the stated smooth projective bundle.

The unique covering family is preserved by
$\operatorname{Gal}(\bar k/k)$. Consequently the geometric ruling
$\bar\rho:Y_{\bar k}\to\PP^1_{\bar k}$ descends to a morphism
$\rho_B:Y\to B$, where $B$ is a $k$-form of $\PP^1$.
More explicitly, each Galois automorphism induces a unique automorphism
of the parameter curve of fibers; uniqueness makes these automorphisms
satisfy the descent cocycle. The smooth genus-zero curve $B$ has a
$k$-rational point because $k$ is finite, and hence
$B\simeq\PP^1_k$. Fixing such an isomorphism gives the required
$k$-morphism $\rho:Y\to\PP^1_k$. In particular, its restriction to
$X$, once the lift below is made, commutes with the $q^2$-Frobenius.

If $S$ is a cone and its vertex belongs to $X$, the restriction of the ideal of the vertex to $X$ is the invertible ideal of a smooth point. The universal property of the blow-up therefore lifts the inclusion $X\hookrightarrow S$ to a morphism $X\to Y$. This lift is a closed immersion: it is a section of the separated base change $Y\times_S X\to X$, followed by the closed immersion $Y\times_S X\hookrightarrow Y$. Its image is the strict transform, since it agrees with it away from the vertex. If the vertex does not belong to $X$, the assertion is immediate. This proves (3).

Each fiber of $\rho$ is mapped isomorphically to its ruling line by $\pi$. Thus if $\Pi$ contains that line, the pullback of the hyperplane section to $Y$ contains the fiber as an effective divisor. Restriction to $\widetilde X$ gives \eqref{eq:fiberdiv}; the restriction is defined since $X$ is nondegenerate and is not contained in a fiber. This argument also applies to fibers passing through the exceptional section.
\end{proof}

For the rest of this section, identify $X$ with $\widetilde X$. Let $H$ denote the pullback of the hyperplane class and $F$ the class of a fiber. Over $\bar k$ we have
\begin{equation}\label{eq:intersections}
 H^2=s,\qquad H\cdot F=1,\qquad F^2=0,\qquad K_Y=-2H+(s-2)F.
\end{equation}
Here $H,F$ generate $\operatorname{Pic}(Y_{\bar k})$. Write $X\sim aH+bF$. The map $f$ is nonconstant by nondegeneracy and has degree $a=X\cdot F$. Since $H\cdot X=q+1$, one obtains $sa+b=q+1$. By adjunction,
\begin{align*}
 2g-2&=X\cdot(X+K_Y)\\
 &=sa^2+2ab-(s+2)a-2b.
\end{align*}
Substitution of $b=q+1-sa$ gives the identity
\begin{equation}\label{eq:genus}
 2g=(a-1)(2q-sa).
\end{equation}
In particular, $a=1$ implies $g=0$, so $a\geq2$ whenever $g>0$.

\begin{lemma}\label{lem:sep}
If $g>0$, the morphism $f$ is separable.
\end{lemma}
\begin{proof}
Suppose that $f$ is inseparable. Its differential is then identically zero. Choose a general geometric point $P$ away from the exceptional locus of $\pi$ and with $f(P)\notin\PP^1(k)$. The tangent line to the Frobenius model of $X$ at $P$ is the ruling line of $S$ through $P$: the tangent vector to $X$ lies in the one-dimensional relative tangent space of $\rho$, and $\pi$ is an isomorphism near $P$. By \eqref{eq:hyper}, the hyperplane $\Pi_P$ contains this tangent line, since its contact order at $P$ is at least $q\geq2$. By \eqref{eq:fiberdiv},
\[
 f^*(f(P))\leq qP+\Phi(P).
\]
As $f(\Phi(P))=\Phi(f(P))\neq f(P)$, the fiber is supported only at $P$. This holds for a general geometric point, so the separable degree of $f$ is one. The function-field extension $\bar k(X)/\bar k(\PP^1)$ is therefore purely inseparable of degree $p^e$ for some $e$. If $L=\bar k(X)$ and $K=\bar k(\PP^1)$, then $L^{p^e}\subseteq K$ and $[L:L^{p^e}]=p^e$. Hence $K=L^{p^e}$. Frobenius twisting preserves genus, so $g(X)=g(\PP^1)=0$, a contradiction.
\end{proof}

The following argument extends the use of rational lines and Frobenius osculating planes in \cite[Section~3]{KT}.

\begin{lemma}\label{lem:rational}
Let $T\in\PP^1(k)$. If $f^{-1}(T)$ contains a non-$k$-rational point $P$, then
\[
 f^*(T)=P+\Phi(P),\qquad \Phi^2(P)=P,
\]
and $a=2$. In particular, if $a>2$, every geometric point in a rational fiber belongs to $X(k)$.
\end{lemma}
\begin{proof}
Let $T\in\PP^1(k)$ and suppose that $P\in f^{-1}(T)$ is not $k$-rational. Then $P$ and $\Phi(P)$ are distinct points in the same fiber. Their images in $S$ are distinct, because $X$ is embedded, and both lie on the ruling line corresponding to $T$. The hyperplane $\Pi_P$ of \eqref{eq:hyper} contains both points, hence the entire line. By \eqref{eq:fiberdiv},
\[
 f^*(T)\leq qP+\Phi(P).
\]
The fiber divisor is Frobenius invariant. It contains $P$ and $\Phi(P)$, and the displayed inequality implies that there are no other points in its support. Thus $\Phi^2(P)=P$ and the two multiplicities in the fiber divisor are equal. The coefficient of $\Phi(P)$ in the right-hand side is one. Consequently $f^*(T)=P+\Phi(P)$, and taking degrees gives $a=2$.
\end{proof}

\begin{proposition}\label{prop:scroll}
Let $X$ be a maximal curve of positive genus over $k$, with Frobenius dimension $r\geq4$. Suppose that its Frobenius model is contained in a surface over $k$ which is geometrically a rational normal scroll. If the ruling morphism has degree $a>2$, then
\begin{equation}\label{eq:key}
 q\leq (r-1)a\leq q+1.
\end{equation}
In particular, $g=c_0(q+1,r)$ and either $r-1\mid q$ or $r-1\mid(q+1)$.
\end{proposition}
\begin{proof}
Each rational point of $X$ lies over a rational point of the base, and each fiber has at most $a$ rational points. Thus, writing $N=\#X(k)$, we have
\begin{equation}\label{eq:upN}
 N\leq a(q^2+1).
\end{equation}
By \eqref{eq:max} and \eqref{eq:genus}, this gives
\[
 q(a-1)(2q-sa)\leq(a-1)(q^2+1).
\]
Cancellation of $a-1>0$ yields $sa\geq q-1/q$. Since $sa$ is an integer, $sa\geq q$.

For the opposite inequality, Lemma~\ref{lem:sep} shows that $f$ is separable, and Lemma~\ref{lem:rational} shows that every geometric point in a rational fiber is rational. Each such fiber has degree $a$, so summing its ramification indices and then summing over $\PP^1(k)$ gives
\begin{equation}\label{eq:deficit}
 a(q^2+1)-N=\sum_{P\in X(k)}(e_P-1),
\end{equation}
where $e_P$ denotes the ramification index of $f$ at $P$. The different exponent at each geometric point is at least $e_P-1$. The Riemann--Hurwitz formula therefore gives
\begin{equation}\label{eq:RH}
 a(q^2+1)-N\leq\deg\Diff(f)=2g-2+2a.
\end{equation}
Inserting \eqref{eq:max} and rearranging, we find
\[
 (a-1)(q^2-1)\leq 2g(q+1),
 \qquad (a-1)(q-1)\leq 2g.
\]
In view of \eqref{eq:genus}, this implies $sa\leq q+1$. This proves \eqref{eq:key}.

If $sa=q$, then in \eqref{eq:c0} we have $m=a$ and $\epsilon=0$. Equation \eqref{eq:genus} gives $2g=q(a-1)=2c_0(q+1,r)$. If $sa=q+1$, then $m=a-1$ and $\epsilon=s-1$. In this case $2g=(a-1)(q-1)$, again equal to $2c_0(q+1,r)$. The divisibility assertions are immediate.
\end{proof}

\section{Proof of the genus dichotomy}
\begin{proof}[Proof of Theorem~\ref{thm:main}]
Put $k=\F_{q^2}$. The case $r=3$ follows from
the genus alternatives \eqref{eq:classical} of \cite[Corollary~1]{KT} and Castelnuovo's bound: the Hermitian genus
exceeds $c_0(q+1,3)$, and the other possibility above the Halphen
number is $c_0(q+1,3)$. We may therefore assume $r\geq4$.
If $q\leq2r-1$, then $c_0(q+1,r)\leq c_1(q+1,r)$ by
\eqref{eq:c0} and \eqref{eq:c1}. Explicitly, for $q\leq r-1$
the Castelnuovo number is zero; for $r\leq q\leq2r-3$ both
numbers are $q-r+1$; for $q=2r-2$ both are $r-1$; and for
$q=2r-1$ both are $r+1$. Castelnuovo's bound proves the assertion
throughout this range.

Suppose that $q\geq2r$ and $g>c_1(q+1,r)$. By Lemma~\ref{lem:frob} the Frobenius embedding is linearly normal and has degree $q+1\geq2r+1$. Theorem~\ref{thm:halphen} gives a surface of minimal degree. As $q+1>2(r-1)$, Lemma~\ref{lem:unique} shows that the surface is unique and defined over $k$.

First assume that the surface is geometrically a rational normal
scroll. Lemma~\ref{lem:resolution} gives its ruling morphism over
$k$, of degree $a$. We check that $a>2$. If $a=1$,
\eqref{eq:genus} gives $g=0$; if $a=2$, it gives $g=q-r+1$.
Writing $q=nr+\eta$ with $n\geq2$ as in \eqref{eq:c1}, we have
\[
 c_1(q+1,r)-(q-r+1)
 =\frac{r(n-1)(n-2)}2+(n-1)\eta+n-1+\delta_{\eta,r-1}>0.
\]
Both cases contradict $g>c_1(q+1,r)$. Proposition~\ref{prop:scroll} now proves the assertion in the scroll case.

In the remaining case, $r=5$ and the surface is geometrically a
Veronese surface. Over $\bar k$, the inverse of the Veronese
isomorphism identifies $X_{\bar k}$ with a smooth plane curve of
degree $h$, where $2h=q+1$. Therefore $q$ is odd, and
\[
 g=\frac{(h-1)(h-2)}2=\frac{(q-1)(q-3)}8.
\]
For odd $q$ the latter number equals $c_0(q+1,5)$ by \eqref{eq:c0}, as is seen by considering $q\equiv1$ or $3\pmod4$. This completes the proof.
\end{proof}

\begin{corollary}\label{cor:congruence}
Let $X$ be a maximal curve over $\F_{q^2}$ of Frobenius dimension $r\geq4$. Suppose that $r\neq5$ or $q$ is even. If neither $q$ nor $q+1$ is divisible by $r-1$, then $g\leq c_1(q+1,r)$.
\end{corollary}
\begin{proof}
If $g>c_1(q+1,r)$, the small-degree comparison in the proof of Theorem~\ref{thm:main} gives $q\geq2r$. The Veronese alternative requires $r=5$ and $q$ odd, so it is excluded. The remaining alternative is a scroll, which implies that $r-1$ divides $q$ or $q+1$, a contradiction.
\end{proof}

The fiber argument also determines the ramification of the ruling morphism. This is the starting point of Sections~\ref{sec:structure} and~\ref{sec:classification}; no Galois hypothesis on the morphism is imposed.
\begin{proposition}\label{prop:ram}
Under the hypotheses of Proposition~\ref{prop:scroll}, write $s=r-1$. The following hold.
\begin{enumerate}
\item If $sa=q+1$, all ramification is tame and occurs at $k$-rational points. There are precisely $q+1$ ramification points, each totally ramified.
\item If $sa=q$, there is exactly one $k$-rational ramification point, and it is totally ramified. In this case $a$ is a power of $p=\operatorname{char}k$.
\end{enumerate}
\end{proposition}
\begin{proof}
By Lemma~\ref{lem:sep}, the ruling morphism is separable. We first
show that every $k$-rational ramification point $P$ is totally
ramified. If its image in $S$ is not the vertex of a cone, the
vanishing of the differential of $f$ at $P$ implies that the tangent
line to $X$ is the ruling line through $P$. The hyperplane $\Pi_P$
of \eqref{eq:hyper} contains this line, and its section on $X$ is
$(q+1)P$. Therefore \eqref{eq:fiberdiv} forces the fiber divisor
to be supported at $P$, so $f^*(f(P))=aP$.

It remains to consider a point $P$ above the vertex in the cone case. The vertex is rational. A hyperplane through the vertex pulls back to the exceptional section plus the pullback of a degree-$s$ hyperplane divisor on the rational normal base curve. This follows immediately from the cone coordinates $[z:w_0:\cdots:w_s]$, where the $w_i$ are proportional to the degree-$s$ monomials in the base coordinates. Applying this to $\Pi_P$, its pullback restricts to $(q+1)P$ on $X$. In particular, the restriction of each of the $s$ fibers appearing in the hyperplane pullback (with multiplicities) must be supported at $P$. There is at least one such fiber, and its restriction has degree $a$. Hence $f^*(f(P))=aP$ in this case as well.

If $sa=q+1$, then $2g=(a-1)(q-1)$, and equality holds in
\eqref{eq:RH}. The different exponent at each geometric point is
at least $e_P-1$. Equality therefore implies that the different
vanishes at every non-$k$-rational point and that its exponent at
each $k$-rational point is exactly $e_P-1$. Hence all ramification
is tame and occurs at $k$-rational points. Equation
\eqref{eq:deficit} gives a total deficit of $(a-1)(q+1)$, and
each ramification point contributes $a-1$. There are therefore
exactly $q+1$ such points, proving (1).

If $sa=q$, then $2g=q(a-1)$, and the left-hand side of
\eqref{eq:deficit} is $a-1$. Each $k$-rational ramification point
contributes $a-1$, so there is exactly one. Since $a$ divides
$q$, it is a power of $p$. This proves (2). Under the standing
hypotheses of Section~\ref{sec:structure}, the absence of
non-$k$-rational ramification in this case will be proved in
Proposition~\ref{prop:wildcover}.
\end{proof}

\begin{remark}
In the cone case the exceptional section has class $E=H-sF$. Its intersection with $X$ is $X\cdot E=b=q+1-sa$. Thus the two possibilities of Proposition~\ref{prop:scroll} give $b=0$ or $b=1$. The Frobenius model avoids the vertex in the former case and passes through it in the latter. When $b=1$ the intersection of the strict transform and exceptional section has length one.
\end{remark}

\section{Structure of the scroll case}\label{sec:structure}\label{sec:cone}

Throughout this section, let $X$ be a maximal curve over
$k=\F_{q^2}$ of Frobenius dimension $r\geq4$, and suppose that
$g>c_1(q+1,r)$ and that its Frobenius model is contained in a
geometrically rational normal scroll. Put $s=r-1$. The small-degree
comparison in the proof of Theorem~\ref{thm:main}, together with
Castelnuovo's bound, gives $q\geq2r$. Thus the scroll is the unique
surface of minimal degree containing the Frobenius model and is
defined over $k$. Let
\[
 f:X\longrightarrow\PP^1_k
\]
be the ruling morphism supplied by Lemma~\ref{lem:resolution},
and let $a=\deg f$. As established in the
proof of Theorem~\ref{thm:main}, $a>2$. Lemma~\ref{lem:sep} and
Proposition~\ref{prop:scroll} give the separability of $f$ and
\[
 sa=q+1\qquad\text{or}\qquad sa=q.
\]
The rational ramification points of $f$ are totally ramified by
Proposition~\ref{prop:ram}.

\subsection{The semigroups at ramification points}

For a geometric point $P\in X(\bar k)$, denote its Weierstrass
semigroup by
\[
 H(P)=\{m\in\mathbb Z_{\geq0}:
       h^0(X_{\bar k},\mathcal O_{X_{\bar k}}(mP))>
       h^0(X_{\bar k},\mathcal O_{X_{\bar k}}((m-1)P))\},
\]
with $0$ included by convention.

For the tame models $y^q+y=x^a$, the semigroups and vanishing sequences below are recorded in \cite[Proposition 2.1]{FGT}. Here they are obtained directly from the scroll hypotheses, before identifying the curve with an explicit model.

\begin{proposition}\label{prop:semigroups}
Under the standing assumptions, the following statements hold.
\begin{enumerate}
\item If $sa=q+1$, then at each of the $q+1$ ramification points $P$
of $f$ one has
\[
 H(P)=\langle a,q\rangle.
\]
The vanishing sequence of $\D$ at such a point is
\[
 (0,1,a,2a,\ldots,sa=q+1).
\]
\item If $sa=q$, let $P$ be the unique rational ramification point
of $f$. Then
\[
 H(P)=\langle a,q+1\rangle,
\]
and the vanishing sequence of $\D$ at $P$ is
\[
 (0,1,a+1,2a+1,\ldots,sa+1=q+1).
\]
\end{enumerate}
\end{proposition}

\begin{proof}
At every $k$-rational point $P$, the fundamental equivalence
identifies $\D$ with the complete series $|(q+1)P|$, which is
very ample by Lemma~\ref{lem:frob}. Its first two vanishing orders at $P$
are therefore $0$ and $1$. Expressing its sections as rational
functions in $L((q+1)P)$ shows that $q+1$ and $q$ are nongaps
at $P$.

If $P$ is a rational point totally ramified for $f$, choose a
$k$-rational coordinate on the base having its only pole at $f(P)$.
Its pullback $t\in k(X)$ satisfies
\[
 (t)_\infty=aP.
\]
Thus $a\in H(P)$. In the first case, $\gcd(a,q)=1$, and hence
$\langle a,q\rangle\subseteq H(P)$. The genus of the numerical
semigroup $\langle a,q\rangle$ is $(a-1)(q-1)/2$, which equals
$g(X)$ by \eqref{eq:genus}. Since $H(P)$ has exactly $g(X)$ gaps,
the inclusion is an equality. In the second case,
$\gcd(a,q+1)=1$ and
$\langle a,q+1\rangle\subseteq H(P)$; the genus of this numerical
semigroup is $(a-1)q/2=g(X)$, so equality follows in the same way.

The numerical-semigroup formula used here follows by taking
$0,b,2b,\ldots,(a-1)b$ as the least elements of
$\langle a,b\rangle$ in the residue classes modulo $a$:
the number of gaps is
\[
 \frac1a\sum_{j=0}^{a-1}jb-\frac{a-1}{2}
 =\frac{(a-1)(b-1)}2
 \qquad\text{when }\gcd(a,b)=1.
\]

In the first case the nongaps at most $q+1$ form the set
$\{0,a,2a,\ldots,sa\}\cup\{q\}$; in the second they form
$\{0,a,2a,\ldots,sa\}\cup\{q+1\}$. The vanishing orders of
$|(q+1)P|$ are obtained by subtracting these nongaps from $q+1$
and arranging the results in increasing order. This proves the
two asserted sequences.
\end{proof}

\subsection{The minimal-degree surface is a cone}

\begin{proposition}\label{prop:cone}
Under the standing assumptions, the Frobenius model is contained
in a rational normal cone $S(0,s)$ over $k$. This cone is the
unique surface of minimal degree containing the model.
If $sa=q+1$, the curve avoids the vertex. If $sa=q$, the vertex
belongs to the curve and corresponds to its unique rational
ramification point for $f$. In particular, a smooth rational
normal scroll does not occur under these assumptions.
\end{proposition}

\begin{proof}
Choose a rational totally ramified point $P$ of $f$, whose
existence follows from Proposition~\ref{prop:ram}, and choose
$t\in k(X)$ with $(t)_\infty=aP$ as in the preceding proof.
If $sa=q+1$, choose $z\in k(X)$ with $(z)_\infty=qP$.
If $sa=q$, choose $z\in k(X)$ with $(z)_\infty=(q+1)P$.
These functions can be chosen over $k$ by the base-change observation
in Section~\ref{sec:preliminaries}.

Proposition~\ref{prop:semigroups} shows that
\[
 1,t,t^2,\ldots,t^s,z
\]
is a basis of $L((q+1)P)$. Indeed, its elements have distinct pole
orders and account for every nongap at most $q+1$. Accordingly,
after a projective change of coordinates over $k$, the complete
Frobenius embedding is
\[
 X\longrightarrow\PP^{s+1},\qquad
 Q\longmapsto[1:t(Q):t(Q)^2:\cdots:t(Q)^s:z(Q)],
\]
with the usual extension at $P$. Write the homogeneous
coordinates as $[X_0:\cdots:X_s:Z]$. The image satisfies the
$2\times2$ minors of
\[
 \begin{pmatrix}
 X_0&X_1&\cdots&X_{s-1}\\
 X_1&X_2&\cdots&X_s
 \end{pmatrix}.
\]
These equations define the rational normal cone $S(0,s)$ with
vertex $V=[0:\cdots:0:1]$, and this cone has degree $s=r-1$.
Lemma~\ref{lem:unique} identifies it with the unique
minimal-degree surface containing the curve.

Every point different from $P$ lies in the chart $X_0=1$, and
therefore differs from $V$. In the first case $t^s$ has pole
order $q+1$, whereas $z$ has pole order $q$. Hence $P$ maps
to the point with $X_s=1$ and all other coordinates zero,
which is not $V$. In the second case $z$ has pole order
$q+1$ and $t^s$ has pole order $q$, so $P$ maps to $V$.
Here $t^s/z$ has valuation one at $P$. Thus the asserted
position of the curve relative to the vertex follows in
both cases.
\end{proof}

\begin{corollary}\label{cor:subcanonical}
Every rational point $P$ totally ramified for $f$ is subcanonical:
\[
 K_X\sim(2g-2)P.
\]
If $sa=q+1$, then for any two distinct ramification points
$P,Q$, the class $[P-Q]\in J_X(k)$ has exact order $a$, where
$J_X$ denotes the Jacobian of $X$.
\end{corollary}

\begin{proof}
For relatively prime positive integers $a,b$, the largest gap
of $\langle a,b\rangle$ is $ab-a-b$. This follows from the
same least representatives modulo $a$ used in the proof of
Proposition~\ref{prop:semigroups}: the largest gap is
$\max_{0\leq j<a}(jb-a)=(a-1)b-a$.
In either case of that proposition this number equals $2g-1$.
Consequently
\[
 \ell((2g-2)P)=\ell((2g-1)P)=g,
\]
where the second equality is Riemann--Roch. Applying
Riemann--Roch once more gives
$\ell(K_X-(2g-2)P)=1$. This divisor has degree zero, so it
is linearly equivalent to zero.

In the tame case, the divisors $f^*(f(P))=aP$ and
$f^*(f(Q))=aQ$ are linearly equivalent. Thus $a[P-Q]=0$.
If the order of $[P-Q]$ were a positive integer smaller than
$a$, a rational function would have its only pole at $P$
of that order. This contradicts
$H(P)=\langle a,q\rangle$, whose least positive element is
$a$.
\end{proof}

\subsection{Geometric gonality and uniqueness of the ruling}

Related uniqueness criteria for pencils on curves with a two-generator Weierstrass semigroup appear in \cite{Coppens}. We give a proof in the present characteristic, including the possibility of an intermediate function field.

\begin{proposition}\label{prop:gonality}
Under the standing assumptions, the geometric gonality of $X$
is $a$, and the ruling is the unique geometric $g^1_a$.
More precisely, every nonconstant morphism
$h:X_{\bar k}\to\PP^1_{\bar k}$ of degree at most $a$ has
degree $a$ and is of the form
\[
 h=\gamma\circ f_{\bar k},
 \qquad \gamma\in\operatorname{PGL}_2(\bar k).
\]
In particular, the gonality over $k$ is also $a$.
\end{proposition}

\begin{proof}
Work over $\bar k$. Choose a $k$-rational totally ramified point
$P$ and a coordinate $t$ for the ruling with
$(t)_\infty=aP$. By Proposition~\ref{prop:semigroups},
\[
 H(P)=\langle a,b\rangle,\qquad
 b=
 \begin{cases}
 q,&sa=q+1,\\
 q+1,&sa=q.
 \end{cases}
\]
In particular $\gcd(a,b)=1$. Moreover
\[
 b-(2a-1)=
 \begin{cases}
 (s-2)a,&sa=q+1,\\
 (s-2)a+2,&sa=q,
 \end{cases}
\]
so $b>2a-1$.

Let $h$ be any nonconstant rational function of degree
$d\leq a$; no separability assumption is imposed on $h$.
Set
\[
 L=\bar k(X),\qquad K=\bar k(t,h),\qquad e=[L:K],
\]
and let $Y$ be the smooth projective curve with function
field $K$. The extension $L/\bar k(t)$ is separable, so
$L/K$ is separable. The degree identities give
\[
 e\mid a,\qquad e\mid d,\qquad
 [K:\bar k(t)]=\frac ae,\qquad
 [K:\bar k(h)]=\frac de.
\]

Let $\pi:X_{\bar k}\to Y$ be the induced morphism, and put
$Q=\pi(P)$. Since the pullback of $t$ has its only pole at $P$,
the pole divisor of $t$ on $Y$ is supported at $Q$, and $P$
is the only point above $Q$. Comparing degrees in the
factorization through $Y$ gives
\[
 (t)_\infty\big|_Y=\frac ae\,Q,\qquad
 \pi^*(Q)=eP.
\]
In particular, every function on $Y$ with its only pole at
$Q$ pulls back to a function on $X$ with its only pole
at $P$. Therefore
\[
 eH_Y(Q)\subseteq H(P)=\langle a,b\rangle.
\]
As $e\mid a$ and $\gcd(e,b)=1$, one has the exact identity
\[
 \{n\in\mathbb Z_{\geq0}:en\in\langle a,b\rangle\}
 =\langle a/e,b\rangle.
\]
Indeed, from $en=ua+vb$ with $u,v\geq0$ one obtains
$e\mid v$, and division by $e$ proves one inclusion;
the reverse inclusion is immediate. Thus
$H_Y(Q)\subseteq\langle a/e,b\rangle$, and comparison
of gap counts yields
\[
 g(Y)\geq\frac{(a/e-1)(b-1)}2.
\]

On the other hand, $t$ and $h$ generate $K$, so the
morphism
\[
 (t,h):Y\longrightarrow\PP^1\times\PP^1
\]
is birational onto its integral image. Its two projection
degrees are $a/e$ and $d/e$. Adjunction on
$\PP^1\times\PP^1$ gives arithmetic genus
$(a/e-1)(d/e-1)$ for this image. Normalization cannot
increase the genus, and hence
\[
 \frac{(a/e-1)(b-1)}2
 \leq g(Y)
 \leq (a/e-1)(d/e-1).
\]
If $a/e>1$, division by $a/e-1$ gives
\[
 \frac{b-1}{2}\leq\frac de-1\leq a-1,
\]
contrary to $b>2a-1$. Thus $e=a$. Since $e\mid d$ and
$d\leq a$, it follows that $d=a$ and $K=\bar k(t)$.
The function $h\in\bar k(t)$ has degree one on the
$t$-line, so it is a fractional linear transformation
of $t$.

The ruling already has degree $a$ and is defined over
$k$, proving both gonality assertions. A $g^1_a$ cannot
have a base divisor, since removing it would produce
a morphism of degree smaller than $a$. The preceding
argument therefore proves uniqueness of the geometric
$g^1_a$ as well.
\end{proof}

\subsection{The wild ruling morphism}\label{sec:wild}

We strengthen the wild alternative of Proposition~\ref{prop:ram} by using
the Hermitian relation for the Frobenius embedding. The Hermitian form
in this argument is allowed to be degenerate. Earlier characterizations
of related maximal curves under a Galois hypothesis appear in
\cite{AG}. Here the Galois property is deduced from the scroll and genus
hypotheses. Once an additive model has been obtained, rationality of all
roots is also a consequence of \cite[Theorem 4.3]{GT}, and its
ramification is described by the standard theory of additive extensions
\cite[Proposition 3.7.10]{Sti}; see also \cite[Section 2]{BMZ}.
We retain direct proofs of these consequences.

\begin{proposition}\label{prop:wildcover}
Let $X$ be a maximal curve over $k=\F_{q^2}$ with Frobenius dimension
$r\geq4$ and $g>c_1(q+1,r)$. Suppose that its minimal-degree surface is
a scroll. Put $s=r-1$, let $f:X\to\PP^1_k$ be the ruling morphism of
degree $a$, and assume $sa=q$. Let $P\in X(k)$ be the unique rational
ramification point of $f$. Then the following statements hold.
\begin{enumerate}
\item The extension $k(X)/k(\PP^1)$ is Galois with elementary abelian
group $H$ of order $a$. After choosing a coordinate $t$ on the base with
$(t)_\infty=aP$, there is a function $w\in k(X)$ such that
\[
 k(X)=k(t,w),\qquad (w)_\infty=(q+1)P,
 \qquad A_H(w)=D(t),
\]
where
\[
 H\subseteq\{c\in k:c^q+c=0\},\qquad
 A_H(T)=\prod_{c\in H}(T-c),\qquad D(t)\in k[t],\quad \deg D=q+1.
\]
Here the Galois group is identified with its subgroup of
translation parameters in $k$. The polynomial $A_H$ is separable
and additive, and the action of
$c\in H$ is $t\mapsto t$, $w\mapsto w+c$.
\item The only geometric ramification point of $f$ is $P$. Its lower
ramification groups are
\[
 H_0(P)=\cdots=H_{q+1}(P)=H,\qquad H_{q+2}(P)=\{1\}.
\]
In particular,
\[
 \Diff(f)=(a-1)(q+2)P.
\]
Every fiber above a $k$-rational point of the base other than
$f(P)$ consists of $a$ distinct $k$-rational points.
\end{enumerate}
\end{proposition}
\begin{proof}
The preceding results give $a>2$, separability of $f$, and
$f^*(f(P))=aP$. Choose a coordinate $t$ as in the statement.
By Proposition~\ref{prop:semigroups},
$H(P)=\langle a,q+1\rangle$. Choose $z\in k(X)$ with
$(z)_\infty=(q+1)P$. Since $sa=q$, the functions
\[
 1,t,\ldots,t^s,z
\]
have distinct pole orders and form a basis of $L((q+1)P)$.
Thus, as in Proposition~\ref{prop:cone}, they give the Frobenius
embedding, and $k(X)=k(t,z)$.

Lemma~\ref{lem:frob} gives a nonzero Hermitian relation of the form
\begin{equation}\label{eq:wildhermitian}
 h z^{q+1}
 +\sum_{j=0}^{s}\bigl(b_jz^qt^j+b_j^qzt^{jq}\bigr)
 +\sum_{i,j=0}^{s}c_{ij}t^{iq+j}=0,
\end{equation}
where $h\in\F_q$, $b_j,c_{ij}\in k$, and $c_{ji}=c_{ij}^q$.
The term $z^{q+1}$ has the uniquely largest pole order $(q+1)^2$ at
$P$, so $h=0$. For $1\leq j\leq s$, the pole order of $z^qt^j$ is
\[
 q(q+1)+aj.
\]
These orders are distinct and exceed the pole orders of all the
remaining types of terms: the terms involving only $t$ have pole order
at most $q(q+1)$, and the terms $zt^{iq}$ have pole order at most
$q(q+1)+1$. Comparing pole orders successively therefore gives
$b_j=0$ for $j\geq1$.

We claim that $b_0\neq0$. Otherwise
\eqref{eq:wildhermitian} would be a polynomial relation in $t$ alone.
The integers $iq+j$, $0\leq i,j\leq s$, are distinct because $s<q$.
As $t$ is transcendental over $k$, all $c_{ij}$ would vanish, contrary
to the relation being nonzero. Put $w=b_0^qz$. We obtain
\begin{equation}\label{eq:wildtrace}
 w^q+w=B(t),\qquad B(t)\in k[t].
\end{equation}

Every root of $T^q+T-B(t)$ is of the form $w+c$, where
$c^q+c=0$. Such constants belong to $k$, since $c^{q^2}=c$.
Thus the minimal polynomial of $w$ over $k(t)$ splits in $k(t,w)$.
It is separable, because $T^q+T-B(t)$ has derivative one. Consequently
$k(X)/k(t)$ is Galois. Its automorphisms act by translations
$w\mapsto w+c$, and their translation parameters form an additive
subgroup $H$ of the displayed trace-zero space. Since the extension
has degree $a$, one has $|H|=a$.

For completeness, $A_H$ is additive by induction on
$\dim_{\F_p}H$. If $H_0$ has codimension one in $H$ and
$c\in H\setminus H_0$, then
\[
 A_H(T)=A_{H_0}(T)^p-A_{H_0}(c)^{p-1}A_{H_0}(T),
\]
with initial case $A_{\{0\}}(T)=T$.
Its roots are distinct, so its derivative is a nonzero constant.
The function $A_H(w)$ is invariant under $H$, hence belongs to $k(t)$.
It has no pole away from $P$. Since $P$ is the unique point above
$t=\infty$, it follows that $A_H(w)=D(t)$ for some $D\in k[t]$.
Its pole order at $P$ is $a(q+1)$, so $\deg D=q+1$.

The polynomial $A_H(W)-D(t)$ is the minimal polynomial of $w$ over
$k(t)$, because it is monic of degree $a$. Its derivative with respect
to $W$ is a nonzero constant. Consequently
\[
 k[t,W]/\bigl(A_H(W)-D(t)\bigr)
\]
is a finite \'etale domain over $k[t]$. Since $k[t]$ is regular,
this domain is regular and hence normal. It is therefore the
integral closure of $k[t]$ in $k(X)$. This proves that no geometric
ramification occurs away from $P$. Moreover, maximality and
$2g=q(a-1)$ give
\[
 \#X(k)=q^2+1+q^2(a-1)=aq^2+1.
\]
The point $P$ is the unique point above infinity, and each of the
$q^2$ finite $k$-rational fibers has at most $a$ rational points.
Equality in their total count forces every such fiber to consist
of $a$ distinct $k$-rational points.

Choose integers $u,v$ with $au+(q+1)v=-1$. Then
$\pi=t^uw^v$ is a uniformizer at $P$. Since $a$ is a positive power
of $p$ and $q+1\equiv1\pmod p$, one has $v\not\equiv0\pmod p$.
For $0\neq c\in H$,
\[
 \sigma_c(\pi)-\pi
 =\pi\bigl((1+c/w)^v-1\bigr).
\]
Since $c/w$ has positive valuation, the expansion is valid in the
completed local ring even if $v<0$. Its first nonzero term is
$vc/w$. Hence
\[
 v_P\bigl(\sigma_c(\pi)-\pi\bigr)=q+2.
\]
The asserted lower ramification filtration follows directly from its
definition. The different exponent is
$\sum_{i\geq0}(|H_i(P)|-1)=(a-1)(q+2)$, proving the last assertion.
\end{proof}

The descent assertion in the next corollary is a special case of
\cite[Theorem 3.10]{GSY}, which applies to every maximal curve of genus
at least two. The fixed-point property for these additive models also
follows from \cite[Section 2]{BMZ}. The proof below obtains the stated
structure from the unique ruling and the fundamental equivalence.

\begin{corollary}\label{cor:wildautomorphisms}
Under the hypotheses of Proposition~\ref{prop:wildcover}, every
geometric automorphism of $X$ fixes $P$ and is defined over $k$.
There is an exact sequence
\[
 1\longrightarrow H\longrightarrow
 \operatorname{Aut}_{\bar k}(X)
 \longrightarrow\Gamma\longrightarrow1,
 \qquad \Gamma\leq\operatorname{AGL}_1(k),
\]
where $\operatorname{AGL}_1(k)$ denotes the group of transformations
$t\mapsto\alpha t+\beta$, with $\alpha\in k^\times$ and $\beta\in k$.
In particular, $\operatorname{Aut}_{\bar k}(X)$ is solvable of derived
length at most three, has a normal Sylow $p$-subgroup with cyclic
quotient, and satisfies
\[
 |\operatorname{Aut}_{\bar k}(X)|\mid a q^2(q^2-1).
\]
\end{corollary}
\begin{proof}
By Proposition~\ref{prop:gonality}, every geometric automorphism
$\sigma$ preserves the ruling pencil. Thus
$f\circ\sigma=\tau_\sigma\circ f$ for a unique
$\tau_\sigma\in\operatorname{PGL}_2(\bar k)$.
Proposition~\ref{prop:wildcover} shows that the covering has only one
branch point, namely $\infty$, and only one point $P$ above it.
It follows that $\tau_\sigma(\infty)=\infty$ and $\sigma(P)=P$.

To obtain descent directly, use $P$ as the rational base point
in the fundamental equivalence.
For every $Q\in X(\bar k)$, comparison of that equivalence at
$\sigma(Q)$ with its image under $\sigma$ at $Q$ gives
\[
 \Phi(\sigma(Q))\sim\sigma(\Phi(Q)),
\]
because $\sigma(P)=P$. On a curve of positive genus, two degree-one
effective divisors are linearly equivalent only when they coincide.
Therefore $\sigma$ commutes with the $q^2$-Frobenius and is defined
over $k$. The induced transformation $\tau_\sigma$ is consequently
an element of $\operatorname{AGL}_1(k)$. The kernel of this action
on the base is precisely the Galois group $H$.

Let $U$ be the subgroup of translations in $\Gamma$. The map taking
$t\mapsto\alpha t+\beta$ to $\alpha$ identifies $\Gamma/U$ with a
subgroup of $k^\times$. Thus $U$ is an elementary abelian $p$-group
and $\Gamma/U$ is cyclic of order prime to $p$. The inverse image of
$U$ in $\operatorname{Aut}_{\bar k}(X)$ is therefore a normal Sylow
$p$-subgroup. Since $H$ is abelian and $\Gamma$ has derived length
at most two, the full automorphism group has derived length at most
three. Finally,
$|\operatorname{Aut}_{\bar k}(X)|=a|\Gamma|$ and
$|\operatorname{AGL}_1(k)|=q^2(q^2-1)$, giving the divisibility.
\end{proof}

\section{Classification and dimension restrictions}\label{sec:classification}
\subsection{A strict comparison of the genus bounds}
\label{subsec:strictcomparison}

The preceding results bring the curves above the Halphen bound within
known classification theorems. We use the theorem of Fuhrmann, Garcia and Torres
\cite[Theorem 2.3]{FGT} for the tame alternative, and the theorem of
Cossidente, Hirschfeld, Korchm\'aros and Torres
\cite[Theorem 1.1]{CHKT} for the Veronese alternative. The
Hermitian-subfield description in the wild case goes back to Garcia and
\"Ozbudak \cite{GO}. We include a direct proof using Artin--Schreier
subcovers to make the normalization over the ruling field explicit.
We first record a numerical comparison that
will also verify the strict genus hypothesis for the examples below.

\begin{lemma}\label{lem:strictcomparison}
If $r\geq4$ and $q\geq2r$, then
\[
 c_0(q+1,r)>c_1(q+1,r).
\]
\end{lemma}
\begin{proof}
Write $t_+=\max\{0,t\}$. The definitions and
\eqref{eq:c1sum} give
\[
\begin{aligned}
 c_0(q+1,r)&=\sum_{i\geq1}\bigl(q-i(r-1)\bigr)_+,\\
 c_1(q+1,r)&=\sum_{i\geq1}\bigl(q+1-ir\bigr)_+
                 +\mathbf 1_{r\mid(q+1)}.
\end{aligned}
\]
Each summand in the first sum is at least the corresponding summand
in the second, and their difference for $i=2$ is one. If
$r\nmid(q+1)$, this proves the assertion. Otherwise $q+1\geq3r$,
and the difference for $i=3$ is two. The difference of the two sums
is then at least three, which remains positive after subtracting the
indicator term.
\end{proof}

\subsection{The tame alternative and its automorphisms}
\label{subsec:tameclassification}

\begin{proposition}
\label{prop:tameclassification}
Under the hypotheses of Proposition~\ref{prop:scroll}, suppose that
$a(r-1)=q+1$. Then $X$ is $k$-isomorphic to the nonsingular projective
model $\mathcal H_a$ of
\begin{equation}\label{eq:tameclassification}
 y^q+y=x^a,\qquad a=\frac{q+1}{r-1}.
\end{equation}
Conversely, let $a\mid(q+1)$, with $a\geq3$ and
$s=(q+1)/a\geq3$. Then $\mathcal H_a$ is maximal over $k$, has
Frobenius dimension $r=s+1$, and satisfies
\[
 g(\mathcal H_a)=\frac{(a-1)(q-1)}2
              =c_0(q+1,r)>c_1(q+1,r).
\]
Its Frobenius model lies on a rational normal cone.
\end{proposition}
\begin{proof}
By Proposition~\ref{prop:ram}, the ruling has a totally ramified
$k$-rational point $P$. Thus $a$ is a nongap at $P$; equivalently,
after moving its image to infinity, the ruling function has pole
divisor $aP$. In the notation of \cite[Theorem 2.3]{FGT}, the
projective dimension of the complete Frobenius series is $n+1$.
Taking $n=r-1$ and $m=a$, its hypotheses are exactly
$m\in H(P)$ and $mn=q+1$. That theorem gives
\eqref{eq:tameclassification}.

For the converse, the morphism from the Hermitian curve
$v^q+v=u^{q+1}$ given by $(u,v)\mapsto(u^s,v)$ dominates
$\mathcal H_a$ over $k$, so $\mathcal H_a$ is maximal.
The degree-$a$ Kummer map to the $y$-line is totally ramified over
the $q$ roots of $y^q+y$ and over infinity, and is unramified
elsewhere. Since $a\mid(q+1)$, it is tame. Riemann--Hurwitz gives
$2g=(a-1)(q-1)$. At the unique point $P_\infty$ above infinity,
the pole orders of $y$ and $x$ are respectively $a$ and $q$.
The numerical semigroup $\langle a,q\rangle$ has exactly
$(a-1)(q-1)/2$ gaps, so
$H(P_\infty)=\langle a,q\rangle$.

The nongaps at most $q+1=as$ are precisely
\[
 0,a,2a,\ldots,(s-1)a,q,as.
\]
Consequently the complete Frobenius series has dimension $s+1$;
it has a basis represented by $1,y,\ldots,y^s,x$. These coordinates
place the Frobenius model on the cone over a rational normal curve
of degree $s$. Formula~\eqref{eq:c0} gives the asserted genus
equality. Finally,
$q=as-1\geq3s-1\geq2(s+1)=2r$, so
Lemma~\ref{lem:strictcomparison} gives the strict inequality.
\end{proof}

\begin{proposition}
\label{prop:tamelifts}
Let $a,s\geq3$ satisfy $as=q+1$. Every geometric automorphism
of $\mathcal H_a$ is defined over $k$, and there is a central
exact sequence
\begin{equation}\label{eq:tameautsequence}
 1\longrightarrow\mu_a\longrightarrow
 \operatorname{Aut}_{\bar k}(\mathcal H_a)
 \longrightarrow\operatorname{PGL}_2(\F_q)
 \longrightarrow1.
\end{equation}
In particular,
\[
 \bigl|\operatorname{Aut}_{k}(\mathcal H_a)\bigr|
   =a q(q^2-1).
\]
\end{proposition}
\begin{proof}
Choose $\delta\in k^*$ with $\delta^q=-\delta$ and write
$y=\delta t$. The equation becomes
\[
 x^a=\delta(t-t^q).
\]
The degree-$a$ map $t$ is branched precisely over
$\PP^1(\F_q)$. By Proposition~\ref{prop:gonality}, every
geometric automorphism preserves this pencil and therefore induces
a fractional linear transformation of $t$ preserving its branch
set. The stabilizer of $\PP^1(\F_q)$ in
$\operatorname{PGL}_2(\bar k)$ is
$\operatorname{PGL}_2(\F_q)$: the images of $0,1,\infty$
determine the fractional linear transformation, and three distinct
points of $\PP^1(\F_q)$ are the images of these points under a
transformation defined over $\F_q$.

For $M=\left(\begin{smallmatrix}A&B\\ C&D\end{smallmatrix}\right)
\in\operatorname{GL}_2(\F_q)$, put
$\gamma_M(t)=(At+B)/(Ct+D)$. Direct calculation gives
\[
 \gamma_M(t)-\gamma_M(t)^q
  =\frac{\det(M)(t-t^q)}{(Ct+D)^{q+1}}.
\]
Every element of $\F_q^*$ is an $a$th power in $k^*$:
indeed, $a\mid(q+1)$ and, for $u\in\F_q^*$,
$u^{(q^2-1)/a}=u^{s(q-1)}=1$. Choose $\lambda\in k^*$
with $\lambda^a=\det(M)$. Then
\begin{equation}\label{eq:tameautlift}
 (t,x)\longmapsto
 \left(\frac{At+B}{Ct+D},
       \frac{\lambda x}{(Ct+D)^s}\right)
\end{equation}
defines a $k$-automorphism of the function field and hence of its
smooth projective curve. Its inverse is obtained from $M^{-1}$
and $\lambda^{-1}$. Thus every element of
$\operatorname{PGL}_2(\F_q)$ lifts.

The kernel consists exactly of the Kummer automorphisms
$(t,x)\mapsto(t,\zeta x)$ with $\zeta\in\mu_a$.
They commute with every lift \eqref{eq:tameautlift}, which proves
centrality. Every geometric automorphism differs from one of these
$k$-defined lifts by an element of this kernel; since
$\mu_a\subset k$, all geometric automorphisms are defined over
$k$. Finally $|\operatorname{PGL}_2(\F_q)|=q(q^2-1)$ gives
the order formula.
\end{proof}

\begin{remark}\label{rem:tameautliterature}
The automorphism groups in Proposition~\ref{prop:tamelifts} are known: the cyclic normal subgroup of order $a$, the quotient $\operatorname{PGL}_2(\F_q)$ and the resulting group order are recorded in \cite[Section 2]{BMZ}; see also \cite[Section 12.1]{HKT}. We retain the proof based on the uniqueness of the gonal pencil, with explicit lifts and centrality of the kernel. Descent to $k$ also follows from \cite[Theorem 3.10]{GSY}. Related automorphism computations for the maximal curve of second largest genus in characteristic two, with applications to algebraic geometry codes, appear in \cite{HuMa}.
\end{remark}

\subsection{The wild alternative: classical Hermitian quotients}
\label{subsec:wildexamples}

The additive quotients used below belong to the classical construction of Garcia and \"Ozbudak \cite{GO}. We include the construction to record their Frobenius dimensions and their position relative to $c_1(q+1,r)$. We use the genus formula for curves defined by additive polynomials \cite[Proposition 3.7.10]{Sti}: if $A\in k[T]$ is additive and separable of degree $p^\nu$ with all roots in $k$, and $e\geq2$ is prime to $p$, then $A(y)=x^e$ defines a curve of genus $(p^\nu-1)(e-1)/2$, with a unique point $P_\infty$ over $x=\infty$, at which $x$ and $y$ have pole orders $p^\nu$ and $e$, respectively.

\begin{proposition}\label{prop:wildexamples}
Let $s\geq3$ be a power of $p$ dividing $q$, and suppose that $a=q/s\geq3$. Let $W=\{c\in k:c^q+c=0\}$, let $V\subseteq W$ be an $\F_p$-subspace of order $s$, and put
\[
 L_V(T)=\prod_{v\in V}(T-v),\qquad B(U)=\prod_{u\in L_V(W)}(U-u).
\]
Then $B$ is additive and separable of degree $a$, with all roots in $k$, and the nonsingular model $\mathcal A_V$ of
\[
 B(u)=x^{q+1}
\]
is a quotient of the Hermitian curve over $k$. It is maximal over $k$, has Frobenius dimension $r=s+1$, and satisfies
\[
 g(\mathcal A_V)=\frac{(a-1)q}{2}=c_0(q+1,r)>c_1(q+1,r).
\]
Its ruling morphism is $x$, of degree $a$, and $sa=q$.
\end{proposition}
\begin{proof}
The polynomial $L_V$ is additive and separable with coefficients in $k$, and its restriction to $W$ is $\F_p$-linear with kernel $V$. Hence $L_V(W)$ is an $\F_p$-subspace of $k$ of order $a$, and $B$ is additive and separable of degree $a$ with roots in $k$. The monic polynomial $B(L_V(T))$ has degree $q$ and vanishes on the $q$ elements of $W$, hence
\[
 B(L_V(T))=T^q+T.
\]
Let $\mathcal H$ be the Hermitian curve $y^q+y=x^{q+1}$. The translations $(x,y)\mapsto(x,y+v)$, $v\in V$, form a group of $k$-automorphisms of $\mathcal H$ of order $s$. The function $u=L_V(y)$ is invariant and satisfies $B(u)=x^{q+1}$. Hence $[k(x,u):k(x)]\leq a$, while $[k(x,y):k(x,u)]\leq s$, since $y$ is a root of $L_V(T)-u$. As $[k(x,y):k(x)]=q=as$, both inequalities are equalities, and $k(x,u)$ is the fixed field of the group. Thus $\mathcal A_V$ is a quotient of $\mathcal H$ and is maximal \cite[Proposition 6]{Lachaud}.

By the genus formula quoted above, $g(\mathcal A_V)=(a-1)q/2$, and at $P_\infty$ the functions $x$ and $u$ have pole orders $a$ and $q+1$. Since $\gcd(a,q+1)=1$, the numerical semigroup $\langle a,q+1\rangle$ has $(a-1)q/2$ gaps, so it equals $H(P_\infty)$. Its elements at most $q+1$ are $0,a,\ldots,sa=q$ and $q+1$. Thus $h^0(\mathcal O((q+1)P_\infty))=s+2$, and the Frobenius dimension is $r=s+1$. The last paragraph of the proof of Proposition~\ref{prop:scroll}, with $sa=q$, gives $g=c_0(q+1,r)$. Finally $q=as\geq3s\geq2(s+1)=2r$, so Lemma~\ref{lem:strictcomparison} gives the strict inequality. As in the proof of Proposition~\ref{prop:cone}, the functions $1,x,\ldots,x^s,u$ give the Frobenius embedding, and the ruling of the cone is given by $x$.
\end{proof}

\begin{example}\label{ex:wildsmall}
For $q=16$ and $s=a=4$, Proposition~\ref{prop:wildexamples} gives a maximal curve over $\F_{256}$ of genus $24$ and Frobenius dimension $5$, above the Halphen number $c_1(17,5)=21$. For $q=9$ and $s=a=3$, it gives a maximal curve over $\F_{81}$ of genus $9$ and Frobenius dimension $4$, above $c_1(10,4)=8$.
\end{example}

\begin{lemma}\label{lem:tracezeropolynomial}
Let $q=p^h\geq3$, let $k=\F_{q^2}$, and let $F\in k[T]$ have
degree at most $q+1$. If
$\operatorname{Tr}_{k/\F_p}(F(t))=0$ for every $t\in k$, then
\[
 F(T)=\lambda T^{q+1}+E(T)^p-E(T)
\]
for some $E\in k[T]$ and $\lambda\in k$ with
$\lambda^q+\lambda=0$.
\end{lemma}
\begin{proof}
Subtracting polynomials of the form $E^p-E$, we may remove all
positive exponents divisible by $p$. Write the resulting polynomial as
$c_0+\sum_{1\leq e\leq q+1,\,p\nmid e}c_eT^e$.
Reduce its trace polynomial modulo $T^{q^2}-T$; the result has
degree less than $q^2$ and vanishes on $k$, so it is zero.

Multiplication of positive exponents by $p$ modulo $q^2-1$
cyclically rotates their $2h$ base-$p$ digits. If $e<q$ and
$p\nmid e$, its units digit is nonzero and its digits in positions
$h,\ldots,2h-1$ are zero. A nontrivial rotation taking another
nonzero digit to the units position moves the original units digit
to a position greater than $h$. It therefore cannot give an exponent
at most $q+1$ that is prime to $p$. Thus each such $e$ has an orbit
of length $2h$, disjoint from the orbits of the other allowed
exponents. The exponent $q+1$ has digits $1$ in positions $0,h$
and has orbit length $h$. Comparing coefficients in the reduced
trace polynomial now gives $c_e=0$ for $e<q$ and
$c_{q+1}+c_{q+1}^q=0$. Finally,
$\operatorname{Tr}_{k/\F_p}(c_0)=0$, so $c_0=b^p-b$ for some
$b\in k$; absorb this constant into $E$.
\end{proof}

\begin{proposition}\label{prop:wildnormalform}
Under the hypotheses of Proposition~\ref{prop:wildcover}, the curve
$X$ is $k$-isomorphic to a quotient $\mathcal A_V$ from
Proposition~\ref{prop:wildexamples}, with $|V|=q/a$.
The isomorphism identifies the ruling $t$ with the coordinate $x$
of that quotient. In particular, $X$ has a model
\[
 B(u)=t^{q+1},
\]
where $B$ is additive and separable of degree $a$, with all roots
in $k$.
\end{proposition}
\begin{proof}
Write $q=p^h$ and $a=p^\nu$. Proposition~\ref{prop:wildcover}
gives $A_H(w)=D(t)$, where $|H|=a$, $\deg D=q+1$, and every
finite $k$-rational fiber of $t$ splits completely. Since $A_H$
is monic, $w$ is integral over $k[t]$ and is regular at every
point above a finite value of $t$. Its value at each such
$k$-rational point therefore belongs to $k$.

Put $H^\vee=\operatorname{Hom}_{\F_p}(H,\F_p)$. For
$0\ne\chi\in H^\vee$, normalize the subspace polynomial of
$\ker\chi$ to obtain an additive polynomial $L_\chi\in k[T]$
of degree $a/p$ whose restriction to $H$ is $\chi$. Since
$L_\chi^p-L_\chi$ vanishes on $H$, there is $c_\chi\in k^*$
such that
\[
 L_\chi(T)^p-L_\chi(T)=c_\chi A_H(T).
\]
Complete splitting now implies
$\operatorname{Tr}_{k/\F_p}(c_\chi D(t))=0$ for every $t\in k$.
By Lemma~\ref{lem:tracezeropolynomial}, there are
$E_\chi\in k[T]$ and $\lambda_\chi\in k$ such that
\[
 z_\chi=L_\chi(w)-E_\chi(t),\qquad
 z_\chi^p-z_\chi=\lambda_\chi t^{q+1},\qquad
 \lambda_\chi^q+\lambda_\chi=0.
\]
Extend $L_\chi$, $c_\chi$, $E_\chi$ and $\lambda_\chi$ by zero for
$\chi=0$. Polynomials of degree less than $a$ are determined
by their restrictions to $H$, so $\chi\mapsto L_\chi$, and
hence $\chi\mapsto c_\chi$, are $\F_p$-linear. The latter
map is injective since $c_\chi\ne0$ for $\chi\ne0$. Let $d$
be the leading coefficient of $D$. The identity from
Lemma~\ref{lem:tracezeropolynomial} gives
$\deg(E_\chi^p-E_\chi)\leq q+1$; this degree cannot equal
$q+1$, which is prime to $p$. Comparing coefficients of
$T^{q+1}$ therefore gives $\lambda_\chi=d\,c_\chi$.
Thus $\chi\mapsto\lambda_\chi$ is also $\F_p$-linear and
injective.

Choose a basis $\chi_1,\ldots,\chi_\nu$ of $H^\vee$. The
functions $z_{\chi_j}$ generate $k(X)$ over $k(t)$: a
translation by $c\in H$ fixes all of them precisely when
$\chi_j(c)=0$ for every $j$, hence when $c=0$.

In the Hermitian function field
$k(t,z)$ with $z^q+z=t^{q+1}$, put
\[
 v_\chi=-\sum_{i=0}^{h-1}(\lambda_\chi z)^{p^i}.
\]
Then $v_\chi^p-v_\chi=\lambda_\chi t^{q+1}$. Since all roots
of an Artin--Schreier polynomial differ by elements of
$\F_p\subset k$, both $k(X)$ and
$k(t,v_{\chi_1},\ldots,v_{\chi_\nu})$ are splitting fields
over $k(t)$ of
\[
 \prod_{j=1}^{\nu}
 \bigl(T^p-T-\lambda_{\chi_j}t^{q+1}\bigr).
\]
They are therefore isomorphic over $k(t)$.

Let $W=\{c\in k:c^q+c=0\}$. For $\lambda_\chi,c\in W$,
the product $\lambda_\chi c$ lies in $\F_q$, and the
translation $z\mapsto z+c$ changes $v_\chi$ by
$-\operatorname{Tr}_{\F_q/\F_p}(\lambda_\chi c)$.
Consequently the corresponding subgroup of Hermitian
translations is
\[
 V=\bigl\{c\in W:
   \operatorname{Tr}_{\F_q/\F_p}(\lambda_\chi c)=0
   \text{ for every }\chi\in H^\vee\bigr\}.
\]
Its fixed field has degree $a$ over $k(t)$, so $|V|=q/a$.
The invariant $u=L_V(z)$ gives $B(u)=t^{q+1}$ exactly as
in Proposition~\ref{prop:wildexamples}.
\end{proof}

\begin{remark}\label{rem:wildnormal}
The Hermitian-subfield conclusion in
Proposition~\ref{prop:wildnormalform} is due to Garcia and
\"Ozbudak \cite{GO} for the maximal function fields defined by
additive equations that they consider. Proposition~\ref{prop:wildcover}
derives the additive Galois structure from the scroll and genus
hypotheses. The proof above gives an independent derivation of the
quotient description and records the normalization over the fixed
ruling field $k(t)$. Lemma~\ref{lem:tracezeropolynomial} expresses
this normalization modulo Artin--Schreier coboundaries for each
character.

A change of additive generator can alter the displayed polynomial
on the right-hand side. For example, the equation
\[
 y^q+y=x^{q+1}+x^q+x
\]
becomes $u^q+u=x^{q+1}$ on setting $u=y-x$. Thus the monomial
normal form concerns an appropriate choice of function-field
generators.
\end{remark}

\subsection{The Veronese alternative and prime square fields}
\label{subsec:veroneseclassification}

\begin{lemma}\label{lem:fermatexception}
Let $q\geq11$ be odd and put $h=(q+1)/2$. The Fermat curve
\begin{equation}\label{eq:fermatexception}
 \mathcal F_h:\quad U^h+V^h+W^h=0
\end{equation}
is maximal over $k$, has Frobenius dimension five, and satisfies
\[
 g(\mathcal F_h)=\frac{(q-1)(q-3)}8
               =c_0(q+1,5)>c_1(q+1,5).
\]
Its Frobenius model lies on a Veronese surface.
\end{lemma}
\begin{proof}
Since $p\nmid h$, the plane curve is nonsingular. The coordinate
squaring map from the Hermitian curve
$U^{q+1}+V^{q+1}+W^{q+1}=0$ dominates $\mathcal F_h$ over $k$,
and hence $\mathcal F_h$ is maximal. Choose $\alpha\in k$ with
$\alpha^h=-1$, and let $P=[\alpha:1:0]$. Such an $\alpha$ exists
because $k$ contains all $(q+1)$st roots of unity. Substitution of
the tangent line $\alpha^{h-1}U+V=0$ into the Fermat equation
leaves $W^h=0$, so the tangent cuts out the divisor $hP$.
It follows that
\[
 \mathcal O_{\mathcal F_h}((q+1)P)
       \simeq\mathcal O_{\mathcal F_h}(2).
\]
As $h\geq6$, restriction of plane conics gives the full
six-dimensional space of sections of this line bundle. Thus the
complete Frobenius embedding is the restriction of the Veronese
embedding of the plane. The plane genus formula and
\eqref{eq:c0} give the displayed equality, and
Lemma~\ref{lem:strictcomparison} applies because $q\geq11>2\cdot5$.
\end{proof}

\begin{corollary}
\label{cor:dimensionfiveclassification}
Let $q\geq11$ be odd, and let $X$ be a maximal curve over $k$ of
Frobenius dimension five and genus $(q-1)(q-3)/8$.
\begin{enumerate}
\item If $q\equiv1\pmod4$, then $X$ is $k$-isomorphic to
$\mathcal F_{(q+1)/2}$.
\item If $q\equiv3\pmod4$, then $X$ is $k$-isomorphic to either
$\mathcal F_{(q+1)/2}$ or $\mathcal H_{(q+1)/4}$.
These two curves are not $k$-isomorphic.
\end{enumerate}
Every curve listed in the conclusion has the stated maximality,
genus, and Frobenius dimension.
\end{corollary}
\begin{proof}
The assumed genus equals $c_0(q+1,5)$ and exceeds $c_1(q+1,5)$
by Lemma~\ref{lem:strictcomparison}. Theorem~\ref{thm:main}
therefore places $X$ on its unique surface of minimal degree.
If this surface is a scroll, the alternative $4a=q$ is impossible
because $q$ is odd. Thus $4a=q+1$, requiring $q\equiv3\pmod4$,
and Proposition~\ref{prop:tameclassification} applies.

Otherwise the surface is geometrically Veronese. It is defined over
$k$ by Lemma~\ref{lem:unique}. Its underlying variety is a form of
$\PP^2$, and such a form over a finite field is split, since the Brauer group of a finite field is zero. Under an
isomorphism with $\PP^2_k$, the hyperplane bundle becomes
$\mathcal O_{\PP^2}(2)$. Thus $X$ has a nonsingular plane model
over $k$ of degree $(q+1)/2$. The classification
\cite[Theorem 1.1]{CHKT} applies because $q^2\geq121$, and
identifies this model with $\mathcal F_{(q+1)/2}$.

Existence and the claimed dimensions follow from
Proposition~\ref{prop:tameclassification} and
Lemma~\ref{lem:fermatexception}. Finally, a $k$-isomorphism between
the two listed curves would preserve their complete Frobenius
series and hence induce a projective equivalence of their Frobenius
models. By Lemma~\ref{lem:unique}, it would carry their associated
surfaces of minimal degree to each other. The surface for
$\mathcal H_{(q+1)/4}$ is a singular cone, whereas the Veronese
surface is smooth. This is impossible.
\end{proof}

\begin{remark}
The corresponding classification in \cite[Theorem~3]{KT} assumes $p\geq5$ and,
respectively, $q\geq17$ or $q\geq19$ in the two residue classes.
Corollary~\ref{cor:dimensionfiveclassification} obtains the same
list for every odd $q\geq11$. Relative to the stated range of
that theorem, the additional parameters are $q=11$, $q=13$,
and $q=3^h$ with $h\geq3$. The case $q=11$ already follows from
\cite[Lemma~13 and Corollaries~3--4]{KT}.
The classification inputs from
\cite{FGT,CHKT} are used with their original attribution; the
genus dichotomy supplies the required geometric alternatives.
\end{remark}

\begin{corollary}
\label{cor:primeclassification}
Let $p\geq11$ be prime and let $k=\F_{p^2}$. The maximal curves
over $k$ whose actual Frobenius dimension $r$ satisfies
\[
 r\geq4,\qquad g>c_1(p+1,r)
\]
are, up to $k$-isomorphism, precisely
\begin{enumerate}
\item $\mathcal H_a$, for the divisors $a\mid(p+1)$ satisfying
$a\geq3$ and $(p+1)/a\geq3$, with
\[
 r=\frac{p+1}{a}+1,\qquad g=\frac{(p-1)(a-1)}2;
\]
\item the Fermat curve $\mathcal F_{(p+1)/2}$, with
\[
 r=5,\qquad g=\frac{(p-1)(p-3)}8.
\]
\end{enumerate}
All these curves are Galois covered over $k$ by the Hermitian curve.
If $\tau(n)$ denotes the number of positive divisors of $n$, their
number of $k$-isomorphism classes is exactly $\tau(p+1)-3$.
\end{corollary}
\begin{proof}
Apply Theorem~\ref{thm:main}. In the scroll alternative put
$s=r-1\geq3$ and let $a>2$ be the ruling degree. The equality
$sa=p$ is impossible for a prime $p$. Consequently $sa=p+1$,
and Proposition~\ref{prop:tameclassification} gives the first
family. The Veronese alternative has $r=5$ and is identified by
Corollary~\ref{cor:dimensionfiveclassification}. Conversely,
Proposition~\ref{prop:tameclassification} and
Lemma~\ref{lem:fermatexception} verify every required property
of the listed curves, including the actual Frobenius dimension
and the strict genus inequality. The tame covering is the quotient
by the cyclic group of order $(p+1)/a$ acting on the first
Hermitian coordinate. The coordinate-squaring covering of the
Fermat curve has group $(\mathbb Z/2\mathbb Z)^2$. Both groups
are defined over $k$.

Put $n=p+1$. As $n\geq12$ is even, its divisors that do not satisfy
$a\geq3$ and $n/a\geq3$ are precisely the four distinct divisors
$1,2,n/2,n$. The first family therefore has $\tau(n)-4$ members.
Different values of $a$ give different genera and hence different
isomorphism classes. The Fermat genus can equal a genus in the
first family only if $a=n/4$. In that case the two curves are
distinguished by the final argument of
Corollary~\ref{cor:dimensionfiveclassification}; otherwise their
genera already distinguish them. Thus the Fermat curve adds one
class, giving $\tau(n)-3$ in total.
\end{proof}

\begin{proof}[Proof of Theorem~\ref{thm:structure}]
Propositions~\ref{prop:semigroups}, \ref{prop:cone} and~\ref{prop:gonality}
prove the cone, semigroup and gonality assertions.
Proposition~\ref{prop:tameclassification} gives the tame equation, and
Proposition~\ref{prop:wildcover} gives the wild Galois cover and its
ramification. In the Veronese case, the proof of
Theorem~\ref{thm:main} gives $r=5$, $q\geq11$ odd and
$g=(q-1)(q-3)/8$. The Veronese part of the proof of
Corollary~\ref{cor:dimensionfiveclassification} then identifies the
curve with the stated Fermat curve. The converse assertions are
Proposition~\ref{prop:tameclassification},
Proposition~\ref{prop:wildexamples} and
Lemma~\ref{lem:fermatexception}.
\end{proof}

\subsection{Restrictions on the Frobenius dimension}
The next observation separates the actual Frobenius dimension $r$ from a numerical threshold $R$ at which the genus is tested.

\begin{proposition}\label{prop:dimensionforcing}
Let $X$ be maximal over $\F_{q^2}$, and let $R\geq4$ be an integer. If
\[
 g>c_1(q+1,R),
\]
then its Frobenius dimension satisfies $r\leq R$. If $r=R$, then $g=c_0(q+1,R)$ and the alternatives of Theorem~\ref{thm:main} apply. In particular, if $R\neq5$ or $q$ is even, and if $R-1$ divides neither $q$ nor $q+1$, then $r\leq R-1$.
\end{proposition}
\begin{proof}
Write $q=nR+\eta$, with $0\leq\eta<R$. The definitions give
\[
 c_1(q+1,R)-c_0(q+1,R+1)=n+\delta_{\eta,R-1}\geq0.
\]
If $r\geq R+1$, monotonicity of the Castelnuovo number gives
\[
 g\leq c_0(q+1,r)\leq c_0(q+1,R+1)\leq c_1(q+1,R),
\]
a contradiction. The remaining assertions follow from Theorem~\ref{thm:main} and Corollary~\ref{cor:congruence}.
\end{proof}

\begin{corollary}\label{cor:dimensionarithmetic}
Suppose that $X$ is maximal, $r\geq4$ and $g>c_1(q+1,r)$. Then
\[
 r\leq\left\lfloor\frac{q+4}{3}\right\rfloor.
\]
If $q=2^h$, the following restrictions hold:
\begin{enumerate}
\item if $r$ is even, then $r-1\mid q+1$ and the ruling is tame;
\item if $r$ is odd, then $r=2^j+1$ for some $2\leq j\leq h-2$, and the ruling is wild.
\end{enumerate}
More generally, if $q=p^h$ and $p\mid r-1$, then $r-1$ is a power of $p$.
\end{corollary}
\begin{proof}
In the scroll case, put $s=r-1$. Since $a\geq3$ and $sa\leq q+1$, we have $3(r-1)\leq q+1$. In the Veronese case, $r=5$ and $q\geq2r$ is odd, so $q\geq11$ and the same bound holds.

For $q=2^h$, the Veronese case is excluded. If $r$ is even, $s$ is odd and at least three, so $s$ cannot divide $q$; hence $sa=q+1$. If $r$ is odd, $s$ is even and cannot divide $q+1$, so $sa=q$. Both $s$ and $a$ are powers of two and at least three. Writing $s=2^j$ gives $j\geq2$ and $h-j\geq2$.

Finally, if $p\mid s$, then $s$ cannot divide $q+1$. The Veronese case would have $s=4$ and odd characteristic, and is therefore also excluded. Hence $s\mid q=p^h$, so $s$ is a power of $p$.

By Proposition~\ref{prop:wildexamples}, every value $r=2^j+1$ with $2\leq j\leq h-2$ in case (2) actually occurs.
\end{proof}

\begin{corollary}\label{cor:force3}
Let $q\equiv1\pmod3$. If $X$ is maximal over $\F_{q^2}$ and
\[
 g>\left\lfloor\frac{q^2-2q+5}{8}\right\rfloor,
\]
then $X$ is Hermitian or its Frobenius dimension is three.
\end{corollary}
\begin{proof}
By \eqref{eq:dim4}, the threshold is $c_1(q+1,4)$. Neither $q$ nor $q+1$ is divisible by three, so Proposition~\ref{prop:dimensionforcing} gives $r\leq3$. The case $r=2$ is the Hermitian curve by the natural embedding theorem \cite{KTembed}.
\end{proof}

\section{Applications to the genus spectrum}\label{sec:spectrum}
\subsection{Frobenius dimension at least four}
For $r=4$ the numbers in \eqref{eq:c0}--\eqref{eq:c1} simplify to
\begin{equation}\label{eq:dim4}
 c_0(q+1,4)=\left\lfloor\frac{(q-1)(q-2)}6\right\rfloor,
 \qquad c_1(q+1,4)=\left\lfloor\frac{q^2-2q+5}{8}\right\rfloor.
\end{equation}
These identities follow by writing $q$ modulo $3$ and modulo $4$, respectively. In this section, put
\[
 L_q=\left\lfloor\frac{q^2-2q+5}{8}\right\rfloor
\]
and define
\[
 \M_{\geq4}(q^2)=\{g(X):X/\F_{q^2}\text{ is maximal and }\dim|(q+1)P_0|\geq4\}.
\]
Here $P_0$ is any rational point of $X$; the dimension is independent of this choice by Lemma~\ref{lem:frob}.

\begin{corollary}\label{cor:4}
For every prime power $q\geq7$,
\[
 \M_{\geq4}(q^2)\cap(L_q,\infty)=
 \begin{cases}
 \{q(q-3)/6\},&q\equiv0\pmod3,\\
 \varnothing,&q\equiv1\pmod3,\\
 \{(q-1)(q-2)/6\},&q\equiv2\pmod3.
 \end{cases}
\]
Every maximal curve with $g>L_q$ and Frobenius dimension at least four has Frobenius dimension exactly four.
\end{corollary}
\begin{proof}
Write $q=4n+\eta$, where $0\leq\eta<4$. The definitions give
\[
 c_1(q+1,4)-c_0(q+1,5)=n+\delta_{\eta,3}\geq0.
\]
Since the Castelnuovo bound is nonincreasing in the ambient dimension, a maximal curve with $r\geq5$ has $g\leq L_q$. Thus a curve contributing to the left-hand side has $r=4$. By Theorem~\ref{thm:main}, its genus is $c_0(q+1,4)$ and its Frobenius model lies on a scroll. If $a$ is the degree of the ruling, Proposition~\ref{prop:scroll} gives $3a\in\{q,q+1\}$. Hence no such curve exists when $q\equiv1\pmod3$. Equation~\eqref{eq:dim4} gives the two stated genera in the other cases.

It remains to prove occurrence above $L_q$. If $q\equiv2\pmod3$, then $q\geq8$ and $a=(q+1)/3\geq3$. Proposition~\ref{prop:tameclassification}, with $s=3$, gives a maximal curve of genus $(q-1)(q-2)/6$ and Frobenius dimension four. Its genus exceeds $L_q$ because
\[
 \frac{(q-1)(q-2)}6-\frac{q^2-2q+5}{8}
 =\frac{(q-7)(q+1)}{24}>0.
\]
If $3\mid q$, write $q=3^h$. The assumption $q\geq7$ gives $h\geq2$, so $a=q/3\geq3$. Proposition~\ref{prop:wildexamples}, again with $s=3$, gives a maximal curve of genus $q(q-3)/6$ and Frobenius dimension four. Here
\[
 \frac{q(q-3)}6-\frac{q^2-2q+5}{8}
 =\frac{q^2-6q-15}{24}>0
\]
because $q\geq9$. This proves the two nonempty cases.
\end{proof}

\subsection{The full spectrum}
For the full genus spectrum, retain $L_q$ and put
\[
 U_q=\frac{q^2-2q+3}{6},\qquad G_q=\frac{(q-1)(q-2)}6.
\]
We use the following estimate of Arakelian, Tafazolian and Torres.
\begin{lemma}[Arakelian--Tafazolian--Torres]\label{lem:ATT}
Suppose $X$ is maximal over $\F_{q^2}$, its Frobenius dimension is $3$, $q\geq7$, $q\not\equiv0\pmod3$, and
\begin{equation}\label{eq:SV}
 (4q-1)(2g-2)>(q+1)(q^2-5q-2).
\end{equation}
Then $g\geq(q^2-2q+3)/6$.
\end{lemma}
\begin{proof}
This is \cite[Proposition 1]{ATT}.
\end{proof}

\begin{proof}[Proof of Theorem~\ref{thm:gap}]
Suppose that $g>L_q$. Since $g$ is an integer, $g>(q^2-2q+5)/8$, and consequently
\begin{align*}
 &(4q-1)(2g-2)-(q+1)(q^2-5q-2)\\
 &\quad > (4q-1)\frac{q^2-2q-3}{4}-(q+1)(q^2-5q-2)\\
 &\quad =\frac{7q^2+18q+11}{4}>0.
\end{align*}
If $r=3$, Lemma~\ref{lem:ATT} implies $g\geq U_q$. If $r=2$, the Frobenius embedding is a smooth plane curve of degree $q+1$, so $g=q(q-1)/2\geq U_q$.

If $r\geq4$, Corollary~\ref{cor:4} rules out $q\equiv1\pmod3$ and gives $g=G_q$ when $q\equiv2\pmod3$. In the latter case the same corollary proves occurrence with $G_q>L_q$. Moreover, $U_q-G_q=(q+1)/6>0$, so $G_q$ lies in the required open interval. This proves both assertions.
\end{proof}

The lower endpoint of Theorem~\ref{thm:gap} is attained. The examples are classical cyclic quotients of the Hermitian curve. The genus values are recorded in \cite[Remark~6]{KT}; see \cite{GSX} for the underlying automorphisms and quotient constructions. We include the genus computation to record the sharpness of this endpoint in every characteristic.

\begin{proposition}\label{prop:boundary}
For every prime power $q\geq7$, there is a maximal curve over $\F_{q^2}$ of genus
\[
 L_q=\left\lfloor\frac{q^2-2q+5}{8}\right\rfloor.
\]
It may be obtained as a quotient of the Hermitian curve by a cyclic group of order four. In particular, the lower endpoint in Theorem~\ref{thm:gap} cannot be decreased.
\end{proposition}
\begin{proof}
Put $k=\F_{q^2}$. A quotient over $k$ of the Hermitian curve is maximal by \cite[Proposition 6]{Lachaud}. We construct an automorphism $\sigma$ of order four and compute the genus $\gamma$ of the quotient. The Riemann--Hurwitz formula is
\begin{equation}\label{eq:boundaryRH}
 q(q-1)-2=4(2\gamma-2)+\deg\Diff(\mathcal H/\langle\sigma\rangle).
\end{equation}

Suppose first that $q\equiv1\pmod4$. On $\mathcal H:y^q+y=x^{q+1}$, choose $i\in\F_q$ with $i^2=-1$ and set
\[
 \sigma(x,y)=(ix,-y).
\]
Since $i^{q+1}=-1$, this is an automorphism of $\mathcal H$. Each of $\sigma$ and $\sigma^3$ fixes precisely $(0,0)$ and $P_\infty$, whereas $\sigma^2$ fixes the $q$ affine points with $x=0$ and also $P_\infty$. The cover is tame, so the degree of the different is $2+(q+1)+2=q+5$. Equation~\eqref{eq:boundaryRH} gives
\[
 \gamma=\frac{(q-1)^2}{8}=L_q.
\]

If $q\equiv3\pmod4$, use the Hermitian model
\[
 X^{q+1}+Y^{q+1}+Z^{q+1}=0
\]
and take $i\in k$ of order four. The projectivity $\sigma=\operatorname{diag}(1,i,-1)$ preserves the curve because $i^{q+1}=1$. The only projective fixed points of $\sigma$ and $\sigma^3$ are the coordinate vertices, none of which lies on the curve. The involution $\sigma^2$ fixes exactly the $q+1$ points on $Y=0$. Thus the degree of the different is $q+1$, and
\[
 \gamma=\frac{q^2-2q+5}{8}=L_q.
\]

Finally, suppose that $q$ is even. On the affine Hermitian model, choose $b\in k$ with $b^q+b=1$ and set
\[
 \sigma(x,y)=(x+1,y+x+b).
\]
This automorphism satisfies $\sigma^2(x,y)=(x,y+1)$ and has order four. No nonidentity element fixes an affine point, so only $P_\infty$ ramifies. At this point $v(x)=-q$, $v(y)=-(q+1)$, and $t=x/y$ is a uniformizer. In characteristic two,
\[
 \sigma(t)-t=\frac{y+x^2+bx}{y(y+x+b)},
 \qquad
 \sigma^2(t)-t=\frac{x}{y(y+1)}.
\]
The first numerator has valuation $-2q$, since $q>1$, and both denominators have valuation $-2(q+1)$. Hence
\[
 i_{P_\infty}(\sigma)=i_{P_\infty}(\sigma^3)=2,
 \qquad i_{P_\infty}(\sigma^2)=q+2.
\]
The different exponent is therefore $q+6$. Equation~\eqref{eq:boundaryRH} yields
\[
 \gamma=\frac{q(q-2)}8=L_q,
\]
where the last equality uses $4\mid q$.
\end{proof}

\begin{corollary}\label{cor:closed4}
Let $q\geq7$ be a prime power with $3\nmid q$. Every maximal curve over $\F_{q^2}$ of genus $L_q$ has Frobenius dimension four. Moreover,
\[
 \M_{\geq4}(q^2)\cap[L_q,\infty)=
 \begin{cases}
 \{L_q\},&q\equiv1\pmod3,\\
 \{L_q,G_q\},&q\equiv2\pmod3.
 \end{cases}
\]
\end{corollary}
\begin{proof}
Let $X$ be maximal of genus $L_q$. In the notation of the proof of Corollary~\ref{cor:4},
\[
 L_q-c_0(q+1,5)=\left\lfloor\frac q4\right\rfloor+
 \delta_{q\bmod4,3}>0.
\]
Thus the Castelnuovo bound excludes $r\geq5$. If $r=3$, the inequality
$L_q>(q^2-2q+5)/8-1$ gives
\begin{align*}
 &(4q-1)(2L_q-2)-(q+1)(q^2-5q-2)\\
 &\qquad>\frac{7q^2-14q+19}{4}>0.
\end{align*}
Lemma~\ref{lem:ATT} would then imply $L_q\geq U_q$, a contradiction. The case $r=2$ gives the Hermitian genus, which is larger than $L_q$. Hence $r=4$. The stated equality now follows from Proposition~\ref{prop:boundary} and Corollary~\ref{cor:4}.
\end{proof}

We now combine Theorem~\ref{thm:gap} with the upper genus alternatives \eqref{eq:classical} from \cite[Corollary~1]{KT}.

\begin{corollary}\label{cor:spectrumband}\label{cor:bandcount}
Let $q\geq7$ be a prime power with $3\nmid q$, and retain $L_q,U_q,G_q$ from Theorem~\ref{thm:gap}. Put
\[
 C_q=\left\lfloor\frac{q^2-q+4}{6}\right\rfloor,
 \qquad h_q=\left\lfloor\frac{(q-1)^2}{4}\right\rfloor,
 \qquad H_q=\frac{q(q-1)}2,
\]
and
\[
 E_q=\begin{cases}
 \varnothing,&q\equiv1\pmod3,\\
 \{G_q\},&q\equiv2\pmod3.
 \end{cases}
\]
Then
\begin{equation}\label{eq:spectrumband}
 \M(q^2)\subseteq
 \bigl([0,L_q]\cap\mathbb Z\bigr)
 \cup\bigl([\lceil U_q\rceil,C_q]\cap\mathbb Z\bigr)
 \cup E_q\cup\{h_q,H_q\}.
\end{equation}
Every maximal curve whose genus lies in $[\lceil U_q\rceil,C_q]$ has Frobenius dimension three.

The upper interval contains exactly
\begin{equation}\label{eq:bandcount}
 b_q=C_q-\lceil U_q\rceil+1=
 \begin{cases}
 (q-1)/6,&q\equiv1\pmod6,\\
 (q+4)/6,&q\equiv2\pmod6,\\
 (q+2)/6,&q\equiv4\pmod6,\\
 (q+7)/6,&q\equiv5\pmod6
 \end{cases}
\end{equation}
integers. In particular,
\[
 \#\bigl(\M(q^2)\cap(L_q,\infty)\bigr)
 \leq b_q+2+\mathbf1_{q\equiv2\pmod3}.
\]
The integer genera excluded by Theorem~\ref{thm:gap} are precisely
\[
 \{L_q+1,\ldots,\lceil U_q\rceil-1\}\setminus E_q.
\]
Their number is
\begin{equation}\label{eq:gapcount}
 N_q=\lceil U_q\rceil-L_q-1-\mathbf1_{q\equiv2\pmod3}
 =\frac{q^2}{24}-\frac q{12}+O(1).
\end{equation}
Relative to the stated results of \cite{KT,ATT}, the additional interval $(L_q,G_q)$ contains exactly
\begin{align}\label{eq:newgapcount}
 n_q&=\max\{0,G_q-L_q-1\}\notag\\
 &=\max\left\{0,\left\lceil\frac{(q-7)(q+1)}{24}\right\rceil-1\right\}
 =\frac{q^2}{24}-\frac q4+O(1)
\end{align}
integers. Here $\mathbf1$ denotes the indicator function.
\end{corollary}
\begin{proof}
Equation~\eqref{eq:classical} gives $g\leq C_q$ or $g\in\{h_q,H_q\}$, and Theorem~\ref{thm:gap} then gives \eqref{eq:spectrumband}. If $\lceil U_q\rceil\leq g\leq C_q$, equation~\eqref{eq:dim4} yields
\[
 g\geq U_q>G_q=c_0(q+1,4),
\]
so the Castelnuovo bound excludes $r\geq4$. The case $r=2$ would give $g=H_q$, whereas
\[
 H_q-C_q\geq\frac{q(q-1)}2-\frac{q^2-q+4}{6}
 =\frac{(q-2)(q+1)}3>0.
\]
Hence every curve in the upper interval has $r=3$.

Writing $q=6k+t$, with $t\in\{1,2,4,5\}$, gives \eqref{eq:bandcount}; all four expressions are positive for the relevant prime powers $q\geq7$. The cardinality bound follows from \eqref{eq:spectrumband}. Counting the integers in $(L_q,U_q)$ and removing $E_q$ gives \eqref{eq:gapcount}. Since $G_q$ is an integer,
\[
 G_q-L_q=\left\lceil\frac{(q-7)(q+1)}{24}\right\rceil,
\]
which proves \eqref{eq:newgapcount}. Bounded floor and ceiling errors give the asymptotic formulas. The maximum with zero includes $q=7$, for which $G_q=L_q$; also $n_8=0$.
\end{proof}

The containment \eqref{eq:spectrumband} does not assert occurrence of every integer in either interval; in particular, $b_q=q/6+O(1)$ counts candidates in the upper interval.

\begin{corollary}\label{cor:Gq}
Let $q\geq8$ be a prime power with $q\equiv2\pmod3$. Up to $\F_{q^2}$-isomorphism, the nonsingular model of $y^q+y=x^{(q+1)/3}$ is the unique maximal curve over $\F_{q^2}$ of genus $G_q=(q-1)(q-2)/6$.
\end{corollary}
\begin{proof}
Let $X$ be a maximal curve of genus $G_q$, with Frobenius dimension $r$. Since $L_q<G_q<U_q$, the proof of Theorem~\ref{thm:gap} shows that $r=4$: the case $r\geq5$ gives $g\leq L_q$, the case $r=3$ gives $g\geq U_q$, and the case $r=2$ gives $g=q(q-1)/2$. By \eqref{eq:dim4}, $G_q=c_0(q+1,4)>c_1(q+1,4)=L_q$. Theorem~\ref{thm:main} places the Frobenius model on a scroll, since the Veronese alternative requires $r=5$. As $3\nmid q$, the ruling satisfies $3a=q+1$, and Proposition~\ref{prop:tameclassification} applies. Existence was shown in the proof of Theorem~\ref{thm:gap}.
\end{proof}
For $q\geq11$, this recovers the endpoint characterization in \cite[Theorem~2(2)]{KT} by a different argument; the statement above also covers the case $q=8$.

\subsection{Numerical consequences}
\begin{corollary}\label{cor:smallfields}
The following nonexistence statements hold:
\[
\begin{aligned}
 14&\notin\M(11^2),\\
 \{19,20,21,22\}\cap\M(13^2)&=\varnothing,\\
 \{29,30,31,32,33,34,35\}\cap\M(16^2)&=\varnothing.
\end{aligned}
\]
\end{corollary}
\begin{proof}
For $q=11$, the values in Theorem~\ref{thm:gap} are $L_q=13$, $G_q=15$ and $U_q=17$. For $q=13$, they are $L_q=18$, $G_q=22$ and $U_q=73/3$; for $q=16$, they are $L_q=28$, $G_q=35$ and $U_q=227/6$. The assertions follow from that theorem.
\end{proof}

\begin{remark}
For $q=151$, the quantities in Corollary~\ref{cor:spectrumband} are
\[
 L_q=2813,\qquad U_q=\frac{11251}{3},\qquad C_q=3775,
\]
and $h_q=5625$, $H_q=11325$. Hence
\[
 \begin{aligned}
 \M(151^2)\subseteq{}&\{0,\ldots,2813\}\cup\{3751,\ldots,3775\}\\
 &\cup\{5625,11325\}.
 \end{aligned}
\]
Above $2813$, there are at most $27$ possible genera: the $25$ upper-interval candidates, which can occur only for curves of Frobenius dimension three, and the two exceptional values. The $N_{151}=937$ excluded integers from $2814$ through $3750$ decompose as follows: the $n_{151}=911$ integers from $2814$ through $3724$ form the additional interval below $G_{151}=3725$ relative to \cite{KT,ATT}; the endpoint $3725$ was already excluded by \cite[Theorem~2(1)]{KT}; and the $25$ integers from $3726$ through $3750$ were already excluded by \cite[Corollary 2]{ATT}. Thus $937=911+1+25$, in agreement with \eqref{eq:gapcount}--\eqref{eq:newgapcount}.
\end{remark}

\begin{remark}\label{rem:attribution}
Corollary~\ref{cor:smallfields} answers the corresponding questions listed in \cite[Section 4]{ATT}. The values $22$ for $q=13$ and $35$ for $q=16$ occur among those questions, although their exclusion is also stated in \cite[Theorem~2(1)]{KT}. The argument above establishes these two exclusions independently of that result; we do not claim them as new relative to its statement. Theorem~\ref{thm:gap} also excludes genus $16$ for $q=11$, genera $23,24$ for $q=13$, and genera $36,37$ for $q=16$, which were already excluded by \cite[Corollary 2]{ATT}.
\end{remark}

\begin{remark}\label{rem:divisibleby3}
The interval conclusions of Theorem~\ref{thm:gap} do not extend unchanged to $3\mid q$. Indeed, for $q=27$ the maximal Giulietti--Korchm\'aros curve \cite{GK} has genus $99$, and
\[
 L_{27}=85<99<113=U_{27},\qquad G_{27}=\frac{325}{3}.
\]
Thus a genus different from $G_{27}$ occurs inside $(L_{27},U_{27})$.
In contrast, the conclusion for Frobenius dimension at least four remains exact: Corollary~\ref{cor:4} gives
\[
 \M_{\geq4}(27^2)\cap(85,\infty)=\{108\}.
\]
The Giulietti--Korchm\'aros curve has Frobenius dimension three, as verified in the introduction, so its genus $99$ is compatible with this statement. No assertion is made here that $99$ and $108$ exhaust the full spectrum inside $(85,113)$.
\end{remark}

\section*{Acknowledgments}
The author was partially supported by CNPq (grant no.~302774/2025-4), FAEPEX (grant no.~3485/25), and FAPESP (grant no.~2024/00923-6).

\section*{Declaration on the use of generative AI}
During the preparation and revision of this manuscript, the author used ChatGPT (\mbox{OpenAI}, GPT-6) for language editing, improving exposition, revising mathematical arguments and locating references. The author takes full responsibility for the mathematical results, proofs, and content of the paper.

\section*{Conflict of Interest}
The author declares no conflict of interest.

\section*{Data Availability Statement}
Data sharing is not applicable to this article as no new data were
created or analyzed in this study.

\end{document}